# STATIONARITY OF SEQUENCES OF NUMBERS OF CONVEX STRUCTURES INDEXED BY ARITY AND ITS RELATION TO THE GROUNDING CONDITION

Aidar Dulliev[*], Daniil Naumikhin[*]

December 7, 2026

## Abstract

We consider integer sequences obtained by enumerating $N$-ary convex structures on finite sets. It is shown that some of them possess the property of stationarity with respect to the arity of convexity. A relation between the onset of stabilization of such a sequence and the grounding property is found and justified. This relation is illustrated by several specific examples on underlying sets with 2, 3, 4, and 5 elements.

Total: 40 pages (translated English text: pp. 1–20; original Russian text: pp. 21–40).

[*] Department of Applied Mathematics and Informatics, Kazan National Research Technical University named after A.N. Tupolev-KAI, Russian Federation. E-mail: {dulliev@yandex.ru, dan.naumihin@yandex.ru}.

We sincerely apologize for the English text below. It has been translated from Russian using a machine translator. The original text in Russian is presented after the English version. Both versions – the English and Russian – are planned to be corrected further.

# 1. Introduction

Let $X$ be an arbitrary set. A *convexity*, or a *convex structure*, $\mathbf{G}$ in $X$ is a family of subsets of $X$ that is closed under arbitrary intersections of its elements and contains $X$; the pair $\left(X, \mathbf{G}\right)$ is then called a *convex space*, or a *convexity space* (a *space with convexity*), and the set $X$ is called the *carrier* of the convexity. Every convexity is in one-to-one correspondence with a *convex hull operator* $\mathbf{g}: 2^X \to 2^X$ satisfying, for all $A \subset B \subset X$, the axioms $A \subset \mathbf{g}\,A$, $\mathbf{g}\,A \subset \mathbf{g}\,B$, $\mathbf{g}\,\mathbf{g}\,A = \mathbf{g}\,A$; this correspondence is given by the rules $\mathbf{g}\,A = \bigcap\limits_{A \subset B \in \mathbf{G}} B$ and $\mathbf{G} = \{A \subset X : \mathbf{g}\,A = A\}$. A convexity $\mathbf{G}$ is called *N-ary* if $A \in \mathbf{G} \Leftrightarrow \forall B \subset A \left(|B| \leq N \Rightarrow \mathbf{g}\,B \subset A\right)$ whenever $A \subset X$. We say that a convexity $\mathbf{G}$ satisfies the *grounding axiom* (such a convexity will also be called a convexity *with grounding*, or a *grounded convexity*) if the condition $\varnothing \in \mathbf{G}.$ holds

The foundations of convexity theory are presented in considerable detail in the monographs by V.P. Soltan [1] and M.L.J. van de Vel [2]. Questions concerning the enumeration of convex structures of various types, and of structures generated by convex ones, on finite carriers have been studied very little. The results obtained to date mainly reduce to the (incomplete) enumeration of other known structures that have been proved to be equivalent to certain convex structures and have been enumerated. The numbers of convex structures on a finite carrier that are distinct in one sense or another depend on the number of elements of the carrier and thus naturally form an integer sequence. Such sequences were studied by the authors in [3]. It was shown there that the two sequences $\left(d^{(N)}(n)\right)_{n \in \mathbb{N}}$ and $\left(d_0^{(N)}(n)\right)_{n \in \mathbb{N}}$, consisting, respectively, of the numbers of all *N*-ary convexities and the numbers of all grounded *N*-ary convexities, are related by the binomial transform $d^{(N)}(n) = \sum\limits_{k=0}^{n} \binom{n}{k} d_0^{(N)}(n-k)$.

Tables 1.1 and 1.2 list the first terms of the sequences $\left(d^{(N)}(n)\right)_{n \in \mathbb{N}}$ and $\left(d_0^{(N)}(n)\right)_{n \in \mathbb{N}}$, together with the OEIS identifiers of these sequences. The sequences A394095, A394616, and A395589 were contributed by the authors.

**Table 1.1. Number of *N*-ary convexities, $d^{(N)}(n)$**

| $N$ \ $n$ | 0 | 1 | 2 | 3 | 4 | 5 | 6 | OEIS |
|---|---|---|---|---|---|---|---|---|
| **0** | 1 | 2 | 4 | 8 | 16 | 32 | 64 | A000079 |
| **1** | 1 | 2 | 7 | 45 | 500 | 9053 | 257151 | A326878 |
| **2** | 1 | 2 | 7 | 61 | 2271 | 600408 | 1556743050 | - |
| **3** | 1 | 2 | 7 | 61 | 2480 | 1373701 | - | - |
| **4** | 1 | 2 | 7 | 61 | 2480 | 1385552 | - | - |

**Table 1.2. Number of grounded *N*-ary convexities, $d_0^{(N)}(n)$**

| $N$ \ $n$ | 0 | 1 | 2 | 3 | 4 | 5 | 6 | OEIS |
|---|---|---|---|---|---|---|---|---|
| **0** | 1 | 1 | 1 | 1 | 1 | 1 | 1 | A000012 |
| **1** | 1 | 1 | 4 | 29 | 355 | 6942 | 209527 | A000798 |
| **2** | 1 | 1 | 4 | 45 | 2062 | 589602 | 1553173541 | A364656 |
| **3** | 1 | 1 | 4 | 45 | 2271 | 1361850 | - | A395658 |
| **4** | 1 | 1 | 4 | 45 | 2271 | 1373701 | - | - |

An analysis of these tables by columns reveals two regularities: (1) the sequences of numbers $d^{(N)}(n)$ and $d_0^{(N)}(n)$ are stationary with respect to the arity $N$, starting from the index $N_0 = n-1$; (2) for $n \geq 2$, the grounding condition moves the initial value of stabilization of the sequence $\left(d^{(N)}(n)\right)_{N \in \mathbb{N}}$ up from $d^{(n-1)}(n)$ to $d^{(n-2)}(n)$, the tail of the sequence being shifted down and the first $n-2$ terms being recalculated; namely, the equality $d^{(n-2)}(n) = d_0^{(n-1)}(n)$ holds. In the present paper, the authors give a justification of these regularities; for the second of them, the corresponding proof is illustrated by several specific examples on carriers with 2, 3, 4, and 5 elements.

## 2. Stationarity of Sequences of Numbers of Convex Structures Indexed by Arity

Throughout what follows, the set $X$ on which the convexity $\mathbf{G}$ is defined is assumed to contain exactly $n \in \mathbb{N}$ elements. We use the following notation: $\sqcup$ is the set-theoretic union of sets under the assumption that they are pairwise disjoint; $|\cdot|$ is the number of elements of a set; $\mathfrak{G}(X)$, $\mathfrak{G}^{(N)}(X)$ are the families of all convexities and of all $N$-ary convexities in $X$, respectively; $\mathfrak{G}_0^{(N)}(X), \mathfrak{G}_{\neg 0}^{(N)}(X) := \mathfrak{G}^{(N)}(X) \setminus \mathfrak{G}_0^{(N)}(X)$ are the families of all $N$-ary convexities in $X$ for which the grounding condition holds and does not hold, respectively; $\mathfrak{G}^{(N)\setminus(M)}(X) := \mathfrak{G}^{(N)}(X) \setminus \mathfrak{G}^{(M)}(X)$ is the family of all *N*-ary convexities in *X* that are not *M*-ary, $M \le N$; $d^{(N)}(n) := \left|\mathfrak{G}^{(N)}(X)\right|, d^{(N)\backslash(M)}(n) := \left|\mathfrak{G}^{(N)\backslash(M)}(X)\right|$; the families $\mathfrak{G}_{\sigma}^{(N)\backslash(M)}(X)$ and the numbers $d_{\sigma}^{(N)}(n), d_{\sigma}^{(N)\backslash(M)}(n), \sigma \in \{0, \neg 0\}$ are defined similarly; if $n \ge 2$, then for $a \in X$ we set $S_a^{n-2}(X) := \left\{B \subset X \mid a \notin B, |B| \le n-2\right\}$, and in all other cases we set $S_a^{n-2}(X) := \varnothing$. For a finite nonempty set $\mathbf{A} \subset 2^X$, we denote by $\mathfrak{c}(\mathbf{A})$ the smallest (with respect to inclusion) convexity containing $\mathbf{A}$; clearly, $\mathfrak{c}(\mathbf{A}) = \bigcap\limits_{\mathbf{A} \subset \mathbf{G} \in \mathfrak{G}(X)} \mathbf{G}$. For an arbitrary convexity $\mathbf{V} \in \mathfrak{G}(X)$, we denote by $C(\mathbf{V})$ the smallest (with respect to inclusion) set belonging to it; clearly, $C(\mathbf{V}) = \bigcap\limits_{A \in \mathbf{V}} A$. Unless otherwise stated, we assume that $\left\{\delta_1, ..., \delta_k\right\} = \varnothing$ for $k \le 0$; in particular, for $k = 0$ we have $\left\{a, b, \delta_1, ..., \delta_k\right\} = \left\{a, b\right\} \cup \left\{\delta_1, ..., \delta_k\right\} = \left\{a, b\right\}$.

**Lemma 1.** *For any* $n \ge 1$, *every n-ary convexity* $\mathbf{G}$ *in X is* $(n-1)$*-ary.*

**Proof.** Let $\mathbf{G}$ be an arbitrary *n*-ary convexity, and let $A \subset X$ be an arbitrary set such that $\mathbf{g}\,B \subset A$ for every set $B \subset A$ containing at most *n*-1 elements. Clearly, if $|A| \le n-1$, then $\mathbf{g}\,B \subset A$ for every $B \subset A, |B| \le n$; hence $A \in \mathbf{G}$ by the *n*-arity of the convexity $\mathbf{G}$. If $|A| = n$, i.e., $A = X$, then $\mathbf{g}\,A \subset A$, and again $\mathbf{g}\,B \subset A$ for every $B \subset A, |B| \le n$; hence $A \in \mathbf{G}$. Thus, the convexity $\mathbf{G}$ is $(n-1)$-ary. ■

**Lemma 2.** *For any* $n \in \mathbb{N}$, *every convexity* $\mathbf{G}$ *in X is n-ary.*

**Proof.** Let $A \subset X$ be an arbitrary set such that $\mathbf{g}\,B \subset A$ for every set $B \subset A$ containing at most *n* elements. Since $|A| \le n$, setting $B = A$ we obtain the inclusion $\mathbf{g}\,A \subset A$, whence, by the properties of the convex hull **g**, we get the equality $\mathbf{g}\,A = A$, i.e., $A \in \mathbf{G}$. But this means that the convexity $\mathbf{G}$ is *n*-ary.

■

**Lemma 3 [1].** *For any* $N, M \in \mathbb{N}, N \le M$, *every N-ary convexity* $\mathbf{G}$ *is M-ary.*

**Proposition 1.** *For every integer* $n \in \mathbb{N}$, *the sequence* $\left(d^{(N)}(n)\right)_{N \in \mathbb{N}}$ *is stationary; moreover,*

*(i) if* $n = 0$, *then all terms of this sequence coincide;*

(ii) *if $n \geq 1$, then the initial index $N_0$ from which the terms of this sequence coincide satisfies the condition $N_0 \leq n-1$; in other words, the following chain of equalities holds:*

$$d^{(n-1)}(n) = d^{(n)}(n) = d^{(n+1)}(n) = \ldots . \tag{*}$$

**Proof.** Assertion (i) is obvious, so we prove only (ii). Lemma 1 yields the inclusion $\mathfrak{G}^{(n)}(X) \subset \mathfrak{G}^{(n-1)}(X)$, and Lemma 3 yields the reverse inclusion. Hence we have the equality $d^{(n-1)}(n) = d^{(n)}(n)$. The remaining equalities in (*) are obtained similarly from Lemmas 2 and 3. ■

**Proposition 2.** *For every integer $n \geq 2$, the following equality holds:*

$$d^{(n-2)}(n) = d_0^{(n-1)}(n). \tag{**}$$

**Proof.** Note that

$$d^{(n-2)}(n) = d_0^{(n-2)}(n) + d_{\neg 0}^{(n-2)}(n).$$

Consequently, the equality (*) to be proved is equivalent to the following one:

$$d_{\neg 0}^{(n-2)}(n) = d_0^{(n-1)}(n) - d_0^{(n-2)}(n),$$

and since

$$d_0^{(n-1)}(n) - d_0^{(n-2)}(n) = d_0^{(n-1)\backslash(n-2)}(n),$$

it is equivalent to the equality

$$d_{\neg 0}^{(n-2)}(n) = d_0^{(n-1)\backslash(n-2)}(n), \tag{**}$$

which we shall prove by constructing a one-to-one correspondence φ between $\mathfrak{G}_0^{(n-1)\backslash(n-2)}(X)$ and $\mathfrak{G}_{\neg 0}^{(n-2)}(X)$.

Take an arbitrary convexity $\mathbf{G} \in \mathfrak{G}_0^{(n-1)\backslash(n-2)}(X)$ (the argument should be supplemented by considering the boundary cases for **G**) and set

$$R := \left\{ a \in X \mid S_a^{n-2}(X) \subset \mathbf{G}, X \backslash \{a\} \notin \mathbf{G} \right\}, \ \rho := |R|, \ \mathbf{P} := \bigcup_{a \in R} S_a^{n-2}(X),$$

$$\Delta^a := \left\{ \left\{ a, \delta_1, \ldots, \delta_k \right\} \mid \delta_i \in X \backslash \{a\}, 1 \leq i \leq k; 0 \leq k \leq n-3 \right\},$$

$$\Delta_b^a := \left\{ \left\{ a, \delta_1, \ldots, \delta_k \right\} \mid \delta_i \in X \backslash \{a,b\}, 1 \leq i \leq k; 0 \leq k \leq n-3; n \geq 4 \right\},$$

$$\Delta_{bc}^a := \left\{ \left\{ a, \delta_1, \ldots, \delta_k \right\} \mid \delta_i, \delta_j \in X \backslash \{a\}, \{\delta_i, \delta_j\} \neq \{b,c\}, 1 \leq i, j \leq k; 0 \leq k \leq n-3; n \geq 5 \right\},$$

$$\Delta^{ab} := \left\{ \left\{ a, b, \delta_1, \ldots, \delta_k \right\} \mid \delta_i \in X \backslash \{a,b\}, 1 \leq i \leq k; 0 \leq k \leq n-4; n \geq 4 \right\},$$

$$\Delta_c^{ab} := \left\{ \left\{ a, b, \delta_1, \ldots, \delta_k \right\} \mid \delta_i \in X \backslash \{a,b,c\}, 1 \leq i \leq k; 0 \leq k \leq n-4; n \geq 5 \right\},$$

The convexity $\mathbf{G}' = \varphi(\mathbf{G}) \in \mathfrak{G}_{\neg 0}^{(n-2)}(X)$ will be constructed according to the rules listed below, which depend on the values taken by $\rho$ and $n$; we agree that if two rules conflict (equal values of $\rho$), preference is given to the one that appears later in the list.

($\rho = 0$): This case is impossible, since it violates the requirement that the convexity $\mathbf{G}$ be ($n$-1)-ary but not ($n$-2)-ary.

($\rho = 1$) :

($n \geq 3$) :

(1.a) $\mathbf{G} = \{X\} \cup S_a^{n-2}(X) \mapsto \mathbf{G}' = \{X\} \cup \Delta^a$;

(1.b) $\mathbf{G} = \mathbf{V} \sqcup S_a^{n-2}(X) \mapsto \mathbf{G}' = \mathbf{V}$, where $\mathbf{V}$ is an arbitrary convexity from $\mathfrak{G}_{\neg 0}^{(n-2)}(X)$ such that $C(\mathbf{V}) = \{a\}$, i.e., $\{a\} \in \mathbf{V}$ (note that the convexities $\mathbf{V}$ that increase $\rho$ for $\mathbf{G}$ are excluded here);

($n \geq 4$) :

(1.c) $\mathbf{G} = \mathbf{V} \sqcup S_a^{n-2}(X) \mapsto \mathbf{G}' = \mathbf{V} \cup \Delta_b^a$, where $\mathbf{V}$ is an arbitrary convexity from $\mathfrak{G}_{\neg 0}^{(n-2)}(X)$ such that $C(\mathbf{V}) = \{a, b\}$ (i.e., $\{a, b\} \in \mathbf{V}$, $\{a\} \notin \mathbf{V}$), and it *lacks two or more* elements of the form $\{a, b, \delta_1, ..., \delta_k\}$ and *all* elements of the form $\{a, b, \delta_1, ..., \delta_{k+1}\}$, $\delta_i \in X \setminus \{a, b\}$, $1 \leq i \leq k+1$, $k = n-4$, $\delta_i \neq \delta_j$ for $i \neq j$;

Note that, by the definition of $\sqcup$, the equality $C(\mathbf{V}) = \{a, b\}$ is equivalent to the condition $\{a, b\} \in \mathbf{V}$ and $\{a\} \notin \mathbf{V}$; a similar remark applies to the other items as well.

(1.d) $\mathbf{G} = \mathbf{V} \sqcup S_a^{n-2}(X) \mapsto \mathbf{G}' = \{X\} \cup \Delta_b^a \cup$
$\cup \{\{a, b, \delta_1, ..., \delta_k\} \notin \mathbf{V} \mid \delta_i \in X \setminus \{a, b\}, 1 \leq i \leq k, k = n-4; \delta_i \neq \delta_j, i \neq j\}$, where $\mathbf{V}$ is an arbitrary convexity from $\mathfrak{G}_{\neg 0}^{(n-2)}(X)$ such that $C(\mathbf{V}) = \{a, b\}$ (i.e., $\{a, b\} \in \mathbf{V}$, $\{a\} \notin \mathbf{V}$), and it *lacks exactly one* element of the form $\{a, b, \delta_1, ..., \delta_k\}$ and *all* elements of the form $\{a, b, \delta_1, ..., \delta_{k+1}\}$, $\delta_i \in X \setminus \{a, b\}$, $1 \leq i \leq k+1$, $k = n-4$, $\delta_i \neq \delta_j$ for $i \neq j$;

(1.e) $\mathbf{G} = \mathbf{V} \sqcup S_a^{n-2}(X) \mapsto \mathbf{G}' = \{X\} \cup \Delta_b^a$, where $\mathbf{V}$ is an arbitrary convexity from $\mathfrak{G}_{\neg 0}^{(n-2)}(X)$ such that $C(\mathbf{V}) = \{a, b\}$ (i.e., $\{a, b\} \in \mathbf{V}$, $\{a\} \notin \mathbf{V}$), and it *contains all* elements of the form $\{a, b, \delta_1, ..., \delta_k\}$ and *lacks all* elements of the form $\{a, b, \delta_1, ..., \delta_{k+1}\}$, $\delta_i \in X \setminus \{a, b\}$, $1 \leq i \leq k+1$, $k = n-4$, $\delta_i \neq \delta_j$ for $i \neq j$;

($n \geq 5$) :

(1.f) $\mathbf{G} = \mathbf{V} \sqcup S_a^{n-2}(X) \mapsto \mathbf{G}' = \mathbf{V} \cup \Delta_{bc}^{a}$, where $\mathbf{V}$ is an arbitrary convexity from $\mathfrak{G}_{\neg 0}^{(n-2)}(X)$ such that $C(\mathbf{V}) = \{a,b,c\}$ (i.e., $\{a,b,c\} \in \mathbf{V}$, $\{a\},\{a,\delta\} \notin \mathbf{V}$, $\delta \neq a$), and it *lacks two or more* elements of the form $\{a,b,c,\delta_1,...,\delta_k\}$ and *all* elements of the form $\{a,b,c,\delta_1,...,\delta_{k+1}\}$, $\delta_i \in X \setminus \{a,b,c\}$, $1 \leq i \leq k+1$, $k = n-5$, $\delta_i \neq \delta_j$ for $i \neq j$;

(1.g) $\mathbf{G} = \mathbf{V} \sqcup S_a^{n-2}(X) \mapsto \mathbf{G}' = \{X\} \cup \Delta_{bc}^{a} \cup$
$\cup \left\{ \{a,b,c,\delta_1,...,\delta_k\} \notin \mathbf{V} \mid \delta_i \in X \setminus \{a,b,c\}, 1 \leq i \leq k, k = n-5; \delta_i \neq \delta_j, i \neq j \right\}$, where $\mathbf{V}$ is an arbitrary convexity from $\mathfrak{G}_{\neg 0}^{(n-2)}(X)$ such that $C(\mathbf{V}) = \{a,b,c\}$ (i.e., $\{a,b,c\} \in \mathbf{V}$, $\{a\},\{a,\delta\} \notin \mathbf{V}$, $\delta \neq a$), and it *lacks exactly one* element of the form $\{a,b,c,\delta_1,...,\delta_k\}$ and *all* elements of the form $\{a,b,c,\delta_1,...,\delta_{k+1}\}$, $\delta_i \in X \setminus \{a,b,c\}$, $1 \leq i \leq k+1$, $k = n-5$, $\delta_i \neq \delta_j$ for $i \neq j$;

(1.h) $\mathbf{G} = \mathbf{V} \sqcup S_a^{n-2}(X) \mapsto \mathbf{G}' = \{X\} \cup \Delta_{bc}^{a}$, where $\mathbf{V}$ is an arbitrary convexity from $\mathfrak{G}_{\neg 0}^{(n-2)}(X)$ such that $C(\mathbf{V}) = \{a,b,c\}$ (i.e., $\{a,b,c\} \in \mathbf{V}$, $\{a\},\{a,\delta\} \notin \mathbf{V}$, $\delta \neq a$), and it contains *all* elements of the form $\{a,b,c,\delta_1,...,\delta_k\}$ and *lacks all* elements of the form $\{a,b,c,\delta_1,...,\delta_{k+1}\}$, $\delta_i \in X \setminus \{a,b,c\}$, $1 \leq i \leq k+1$, $k = n-5$, $\delta_i \neq \delta_j$ for $i \neq j$;

(1.i) we continue this procedure, acting similarly to items (1.c)–(1.h), up to the sets $\mathbf{V}$ (*inclusive*) for which the following conditions hold simultaneously:

1°. $\exists \{a,\delta_1,...,\delta_k\} \in \mathbf{V}$, an element such that $C(\mathbf{V}) = \{a,\delta_1,...,\delta_k\}$ and $\delta_i \in X \setminus \{a\}$, $1 \leq i \leq k$, $k = n-3$, $\delta_i \neq \delta_j$ for $i \neq j$;

2°. $\forall \{a,\delta_1,...,\delta_k\} \notin \mathbf{V}$, for which $\delta_i \in X \setminus \{a\}$, $1 \leq i \leq k$, $k = n-2$, $\delta_i \neq \delta_j$ for $i \neq j$;

($n \geq 4$) :

(1.j) $\mathbf{G} = \mathbf{V} \sqcup S_a^{n-2}(X) \mapsto \mathbf{G}' = \mathbf{V} \cup \Delta_{b}^{a}$, where $\mathbf{V}$ satisfies the same conditions as in item (1.c), except for one: $\mathbf{V}$ *contains* elements of the form $\{a,b,\delta_1,...,\delta_{k+1}\}$, $\delta_i \in X \setminus \{a,b\}$, $1 \leq i \leq k+1$, $k = n-4$, $\delta_i \neq \delta_j$ for $i \neq j$; (merge this item into item c)?);

(1.k) $\mathbf{G} = \mathbf{V} \sqcup S_a^{n-2}(X) \mapsto \mathbf{G}' = \Delta_{b}^{a} \cup$
$\cup\, \mathbf{c}\left\{ \{a,b,\delta_1,...,\delta_k\} \in \mathbf{V} \mid \exists \{a,b,\delta_1,...,\delta_{k+1}\} \in \mathbf{V}, \{a,b,\delta_1,...,\delta_k\} \subset \{a,b,\delta_1,...,\delta_{k+1}\}, \right.$
$\left. \delta_i \in X \setminus \{a,b\}, 1 \leq i \leq k+1, k = n-4; \delta_i \neq \delta_j, i \neq j \right\} \cup$
$\cup\, \mathbf{c}\left\{ \{a,b,\delta_1,...,\delta_{k+1}\} \in \mathbf{V} \mid \delta_i \in X \setminus \{a,b\}, 1 \leq i \leq k+1, k = n-4; \delta_i \neq \delta_j, i \neq j \right\}$, where $\mathbf{V}$

satisfies the same conditions as in item (1.d), except for one: $\mathbf{V}$ *contains* elements of the form $\left\{a,b,\delta_1,...,\delta_{k+1}\right\}$, $\delta_i \in X \setminus \{a,b\}$, $1 \le i \le k+1$, $k = n-4$, $\delta_i \ne \delta_j$ for $i \ne j$; (merge this item into item d)?);

(1.l) $\mathbf{G} = \mathbf{V} \sqcup S_a^{n-2}(X) \mapsto \mathbf{G}' = \Delta_b^a \cup$

$\cup\, \mathbf{c}\left\{\left\{a,b,\delta_1,...,\delta_{k+1}\right\} \in \mathbf{V} \mid \delta_i \in X \setminus \{a,b\}, 1 \le i \le k+1, k = n-4; \delta_i \ne \delta_j, i \ne j\right\}$, where $\mathbf{V}$ satisfies the same conditions as in item (1.e), except for one: $\mathbf{V}$ *contains* elements of the form $\left\{a,b,\delta_1,...,\delta_{k+1}\right\}$, $\delta_i \in X \setminus \{a,b\}$, $1 \le i \le k+1$, $k = n-4$, $\delta_i \ne \delta_j$ for $i \ne j$; (merge this item into item e)?);

($n \ge 3$) :

(1.m) $\mathbf{G} = \mathbf{V} \sqcup S_a^{n-2}(X) \mapsto \mathbf{G}' = \{X\} \cup \Delta^a \cup \mathbf{V}$, where $\mathbf{V}$ is such that $\mathbf{V} \setminus \{X\}$ consists of *exactly one* element of the form $\left\{a,\delta_1,...,\delta_{k+1}\right\}$, $\delta_i \in X \setminus \{a\}$, $1 \le i \le k+1$, $k = n-3$, $\delta_i \ne \delta_j$ for $i \ne j$; (merge this item into item a)?);

(1.n) we continue this procedure, acting similarly to items (1.j)–(1.m).

Possibly, instead of (h)—(l), excluding (j), the following items would be suitable:

(h*)—(l*) $\mathbf{G} = \mathbf{V} \cup S_a^{n-2}(X) \mapsto \mathbf{G}' = \mathbf{c}\left(\mathbf{V} \setminus \left\{\{a,b\}\right\}\right) \cup \Delta_b^a$, where $\mathbf{V}$ is an arbitrary convexity from $\mathfrak{G}_{\neg 0}^{(n-2)}(X)$ such that $\{a,b\} \in \mathbf{V}$, $\{a\} \notin \mathbf{V}$, and it may already contain elements of the form $\left\{a,b,\delta_1,...,\delta_{k+1}\right\}$, $\delta_i \in X \setminus \{a,b\}$, $1 \le i \le k+1$, $k = n-4$, $\delta_i \ne \delta_j$ for $i \ne j$;

($\rho = 2$):

($n \ge 4$) :

(2.a) $\mathbf{G} = S_a^{n-2}(X) \cup S_b^{n-2}(X) \mapsto \mathbf{G}' = \{X\} \cup \Delta^{ab}$;

(2.b) $\mathbf{G} = \mathbf{V} \sqcup \left(S_a^{n-2}(X) \cup S_b^{n-2}(X)\right) \mapsto \mathbf{G}' = \mathbf{V}$, where $\mathbf{V}$ is an arbitrary convexity from $\mathfrak{G}_{\neg 0}^{(n-2)}(X)$ such that $C(\mathbf{V}) = \{a,b\}$, i.e., $\{a,b\} \in \mathbf{V}$;

($n \ge 5$) :

(2.c) $\mathbf{G} = \mathbf{V} \sqcup S\left({}_a^{n-2}(X) \cup S_b^{n-2}(X)\right) \mapsto \mathbf{G}' = \mathbf{V} \cup \Delta_c^{ab}$, where $\mathbf{V}$ is an arbitrary convexity from $\mathfrak{G}_{\neg 0}^{(n-2)}(X)$ such that $C(\mathbf{V}) = \{a,b,c\}$ (i.e., $\{a,b,c\} \in \mathbf{V}$, $\{a,b\} \notin \mathbf{V}$), and it *lacks two or more* elements of the form $\left\{a,b,c,\delta_1,...,\delta_k\right\}$ and *all* elements of the form $\left\{a,b,c,\delta_1,...,\delta_{k+1}\right\}$, $\delta_i \in X \setminus \{a,b,c\}$, $1 \le i \le k+1$, $k = n-5$, $\delta_i \ne \delta_j$ for $i \ne j$;

(2.d) $\mathbf{G} = \mathbf{V} \sqcup \left(S_a^{n-2}(X) \cup S_b^{n-2}(X)\right) \mapsto \mathbf{G}' = \{X\} \cup \Delta_c^{ab} \cup$

$\cup \left\{\left\{a,b,c,\delta_1,...,\delta_k\right\} \notin \mathbf{V} \mid \delta_i \in X \setminus \{a,b,c\}, 1 \le i \le k, k = n-5; \delta_i \ne \delta_j, i \ne j\right\}$, where $\mathbf{V}$ is an arbitrary convexity from $\mathfrak{G}_{\neg 0}^{(n-2)}(X)$ such that $C(\mathbf{V}) = \{a,b,c\}$ (i.e., $\{a,b,c\} \in \mathbf{V}$, $\{a,b\} \notin \mathbf{V}$), and it *lacks exactly one* element of the form $\left\{a,b,c,\delta_1,...,\delta_k\right\}$ and *all* elements of the form $\left\{a,b,c,\delta_1,...,\delta_{k+1}\right\}$, $\delta_i \in X \setminus \{a,b,c\}$, $1 \le i \le k+1$, $k = n-5$, $\delta_i \ne \delta_j$ for $i \ne j$;

(2.e) $\mathbf{G} = \mathbf{V} \sqcup \left(S_a^{n-2}(X) \cup S_b^{n-2}(X)\right) \mapsto \mathbf{G}' = \{X\} \cup \Delta_c^{ab}$, where $\mathbf{V}$ is an arbitrary convexity from $\mathfrak{G}_{\neg 0}^{(n-2)}(X)$ such that $C(\mathbf{V}) = \{a,b,c\}$ (i.e., $\{a,b,c\} \in \mathbf{V}$, $\{a,b\} \notin \mathbf{V}$), and it *contains all* elements of the form $\left\{a,b,c,\delta_1,...,\delta_k\right\}$ and *lacks all* elements of the form $\left\{a,b,c,\delta_1,...,\delta_{k+1}\right\}$, $\delta_i \in X \setminus \{a,b,c\}$, $1 \le i \le k+1$, $k = n-5$, $\delta_i \ne \delta_j$ for $i \ne j$;

(2.f) we continue this procedure, acting similarly to items (2.c)–(2.e), up to the sets $\mathbf{V}$ (*inclusive*) for which the following conditions hold simultaneously:

1°. $\exists \left\{a,b,\delta_1,...,\delta_k\right\} \in \mathbf{V}$, an element such that $C(\mathbf{V}) = \{a,b,\delta_1,...,\delta_k\}$ and $\delta_i \in X \setminus \{a,b\}$, $1 \le i \le k$, $k = n-4$, $\delta_i \ne \delta_j$ for $i \ne j$;

2°. $\forall \left\{a,b,\delta_1,...,\delta_k\right\} \notin \mathbf{V}$, for which $\delta_i \in X \setminus \{a,b\}$, $1 \le i \le k$, $k = n-3$, $\delta_i \ne \delta_j$ for $i \ne j$;

($n \ge 5$) :

(2.g) $\mathbf{G} = \mathbf{V} \sqcup \left(S_a^{n-2}(X) \cup S_b^{n-2}(X)\right) \mapsto \mathbf{G}' = \mathbf{V} \cup \Delta_c^{ab}$, where $\mathbf{V}$ is defined similarly to items (2.c) and (1.j);

(2.h) $\mathbf{G} = \mathbf{V} \sqcup \left(S_a^{n-2}(X) \cup S_b^{n-2}(X)\right) \mapsto \mathbf{G}' = \Delta_c^{ab} \cup$

$\cup\, \mathbf{c}\left\{\left\{a,b,c,\delta_1,...,\delta_k\right\} \in \mathbf{V} \mid \exists \left\{a,b,c,\delta_1,...,\delta_{k+1}\right\} \in \mathbf{V}, \left\{a,b,c,\delta_1,...,\delta_k\right\} \subset \left\{a,b,c,\delta_1,...,\delta_{k+1}\right\},\right.$

$\left.\delta_i \in X \setminus \{a,b,c\}, 1 \le i \le k+1, k = n-5; \delta_i \ne \delta_j, i \ne j\right\} \cup$

$\cup\, \mathbf{c}\left\{\left\{a,b,c,\delta_1,...,\delta_{k+1}\right\} \in \mathbf{V} \mid \delta_i \in X \setminus \{a,b,c\}, 1 \le i \le k+1, k = n-5; \delta_i \ne \delta_j, i \ne j\right\}$, where $\mathbf{V}$ is defined similarly to items (2.d) and (1.k);

(2.i) $\mathbf{G} = \mathbf{V} \sqcup \left(S_a^{n-2}(X) \cup S_b^{n-2}(X)\right) \mapsto \mathbf{G}' = \Delta_c^{ab} \cup$

$\cup\, \mathbf{c}\left\{\left\{a,b,c,\delta_1,...,\delta_{k+1}\right\} \in \mathbf{V} \mid \delta_i \in X \setminus \{a,b,c\}, 1 \le i \le k+1, k = n-5; \delta_i \ne \delta_j, i \ne j\right\}$, where $\mathbf{V}$ is defined similarly to items (2.e) and (1.l);

($n \ge 4$) :

(2.j) $\mathbf{G} = \mathbf{V} \sqcup \left( S_a^{n-2}(X) \cup S_b^{n-2}(X) \right) \mapsto \mathbf{G}' = \{X\} \cup \Delta^{ab} \cup \mathbf{V}$, where $\mathbf{V}$ is such that $\mathbf{V} \setminus \{X\}$ consists of *exactly one* element of the form $\left\{ a, b, \delta_1, ..., \delta_{k+1} \right\}$, $\delta_i \in X \setminus \{a, b\}$, $1 \le i \le k+1$, $k = n-4$, $\delta_i \ne \delta_j$ for $i \ne j$; (merge this item into item a)?);

(2.k) we continue this procedure, acting similarly to items (2.g)–(2.j).

($\rho = 3, ..., n-2$): The argument is similar.

($\rho = n-1$): Clearly, this case coincides completely with $\rho = n$, since for any $a_i \in X$, $1 \le i \le n$, with $a_i \ne a_j$ for $i \ne j$, the equality $S_{a_1}^{n-2}(X) \cup ... \cup S_{a_{n-1}}^{n-2}(X) = S_{a_1}^{n-2}(X) \cup ... \cup S_{a_n}^{n-2}(X)$ holds.

($\rho = n$):

(n.a) $\mathbf{G} = S_{a_1}^{n-2}(X) \cup ... \cup S_{a_n}^{n-2}(X) \cup \{X\} \mapsto \mathbf{G}' = \{X\}$;

(n.b) $\mathbf{G} = \mathbf{V} \cup S_{a_1}^{n-2}(X) \cup ... \cup S_{a_n}^{n-2}(X) \mapsto \mathbf{G}' = \mathbf{V}$, where $\mathbf{V}$ is an arbitrary convexity from $\mathfrak{G}_{\neg 0}^{(n-2)}(X)$ such that the set $\mathbf{V} \setminus \{X\}$ consists of a *single* element, namely, an element of the form $X \setminus \{\delta\}$, $\delta \in X$.

We now proceed to prove that the constructed correspondence $\varphi$ is one-to-one. Take an arbitrary convexity $\mathbf{G}' \in \mathfrak{G}_{\neg 0}^{(n-2)}(X)$. Clearly, the number of elements in $C(\mathbf{G}')$ uniquely determines the value $\rho(\mathbf{G})$ for the preimage $\mathbf{G} \in \varphi^{-1}(\mathbf{G}')$. For a given value of $\rho$, the rules for constructing $\mathbf{G}'$ completely exhaust all its possible variants in $\mathfrak{G}_{\neg 0}^{(n-2)}(X)$, with an intermediate splitting into two classes of convexities: those containing and those not containing elements of the form $X \setminus \{a\}$. Therefore, the image of the correspondence $\varphi$ coincides with $\mathfrak{G}_{\neg 0}^{(n-2)}(X)$. That $\varphi$ is single-valued and injective again follows from the construction: all the convexities on both the left-hand and the right-hand sides of the expressions $\cdot \mapsto \cdot$ defining $\varphi$ are distinct.

■

## 3. Examples of the correspondence φ for $n = 2,3,4,5$.

Tables 3.1–3.4 present examples of the correspondence $\varphi : \mathfrak{G}_{0}^{(n-1)\backslash(n-2)}(X) \to \mathfrak{G}_{\neg 0}^{(n-2)}(X)$ constructed in Section 2 for $|X| = n = 2,3,4,5$, respectively. Where no confusion can arise, sets of the form $\{a,b, \ldots,c\}$ are written in the abbreviated form $ab \ldots c$. For a finite nonempty set $\mathbf{A} \subset 2^X$, $\tau(\mathbf{A})$ denotes the nonincreasing finite sequence of the cardinalities of all its elements. For $\mathbf{A} = \varnothing$ we set $\tau(\mathbf{A}) = \varnothing$. In the tables, the terms of this sequence are separated by spaces. The penultimate column of each table gives a reference to the item of the rule (ρ.–) by which φ is realized in the given row; the last column of Tables 3.1, 3.2, and 3.3 gives the number of distinct convexities $\mathfrak{G}_{0}^{(n-1)\backslash(n-2)}(X)$ (and hence also $\mathfrak{G}_{\neg 0}^{(n-2)}(X)$) obtained by varying **V** and **P** with $\tau(\mathbf{V} \backslash \{X\})$ fixed. (For Table 3.4, the data for the last column have not yet been obtained.) The last row of Tables 3.1, 3.2, and 3.3 gives the value $d_{\neg 0}^{(n-2)}(n)$, which equals the sum of the numbers in all the preceding rows.

**Table 3.1.** $n = 2, X = ab$, $S_a^0(X) = \{\varnothing\}, \Delta^a = \varnothing$

| No. | $\mathfrak{G}_{0}^{(1)\backslash(0)}(X)$ | | | $\mathfrak{G}_{\neg 0}^{(0)}(X)$ | (ρ. –) | Count |
|---|---|---|---|---|---|---|
| | $\tau(\mathbf{V} \backslash \{X\})$ | **V** | **P** | | | |
| 1. | $\varnothing$ | $ab$ | $S_a^0(X)$ | $\Delta^a; ab$ [*] | ($n$.a)=(2.a) | 1 |
| 2. | 1 | $ab, a$ | $S_a^0(X)$ | $\Delta^a; ab, a$ | ($n$–1.b)=(1.b) | 2 |
| Total $d_{0}^{(1)\backslash(0)}(2) = d_{\neg 0}^{(0)}(2) =$ | | | | | | 3=3 |
| | | | | | | |

[*] Here and below in this column, the set $\Delta^a$ is assumed to be included in $\mathfrak{G}_{\neg 0}^{(0)}(X)$ as a subset rather than as an element.

**Table 3.2.** $n = 3, X = abc$, $S_a^1(X) = \{\{b\},\{c\},\varnothing\}, \Delta^a = \{\{a\}\}, \Delta_b^a = \varnothing, \Delta^{ab} = \varnothing$

| No. | $\mathfrak{G}_0^{(2)\backslash(1)}(X)$ | | | $\mathfrak{G}_{\neg 0}^{(1)}(X)$ | (ρ. –) | Count |
|---|---|---|---|---|---|---|
| | $\tau(\mathbf{V}\setminus\{X\})$ | $\mathbf{V}\setminus\{X\}$ | **P** | | | |
| 1. | $\varnothing$ | $\varnothing$[†] | $S_a^1(X)$ | $\Delta^a$ [‡] [ = *a*] | (1.a) | 3 |
| 2. | 2 2 1 | *ab*, *ac*, *a* | $S_a^1(X)$ | *ab*, *ac*, *a* | (1.b) | 3 |
| 3. | 2 | *ab* | $S_a^1(X)$ | $\Delta^a$ ; *ab* [ = *ab*, *a*] | (1.m) | 6 |
| 4. | $\varnothing$ | $\varnothing$ | $S_a^1(X) \cup S_b^1(X)$ | *abc* [= $\Delta^{ab}$, *abc*] | (*n*.a) | 1 |
| 5. | 2 | *ab* | $S_a^1(X) \cup S_b^1(X)$ | *ab* [= $\Delta^{ab}$, *ab*] | (*n*–1.b)=<br>(2.j) | 3 |
| Total $d_0^{(2)\backslash(1)}(3) = d_{\neg 0}^{(1)}(3) =$ | | | | | | 16=16 |
| | | | | | | |

**Table 3.3.** $n = 4, X = abcd$, $S_a^2(X) = \{bc, bd, cd, b, c, d, \varnothing\}, \Delta^a = \{a, ab, ac, ad\}, \Delta_b^a = \{a, ac, ad\}, \Delta_{bc}^a = \varnothing, \Delta^{ab} = \{ab\}, \Delta^{abc} = \varnothing$

| No. | $\mathfrak{G}_0^{(3)\backslash(2)}(X)$ | | | $\mathfrak{G}_{\neg 0}^{(2)}(X)$ | ρ, (-) | Count |
|---|---|---|---|---|---|---|
| | $\tau(\mathbf{V}\setminus\{X\})$ | $\mathbf{V}\setminus\{X\}$ | **P** | | | |
| 1. | $\varnothing$ | $\varnothing$[§] | $S_a^2(X)$ | $\Delta^a$ [**] | (1.a) | 4 |

[†] Here and below in this column, it is assumed that $X \in \mathbf{V}$.

[‡] Here and below in this column: (1) the carrier *X* is omitted except in row 4; (2) the set $\Delta^{\bullet}$ is included in $\mathfrak{G}_{\neg 0}^{(1)}(X)$ as a subset rather than as an element.

[§] Here and below in this column, it is assumed that $X \in \mathbf{V}$.

[**] Here and below in this column: (1) the carrier *X* is omitted except in row 18; (2) the set $\Delta_{\bullet}^{\bullet}$ is included in $\mathfrak{G}_{\neg 0}^{(2)}(X)$ as a subset rather than as an element.

| | | | | | | |
|---|---|---|---|---|---|---|
| 2. | 1 | *a* | $S_a^2(X)$ | *a* | (1.b) | 4 |
| 3. | 2 1 | *ab*, *a* | $S_a^2(X)$ | *ab*, *a* | (1.b) | 12 |
| 4. | 3 1 | *abc*, *a* | $S_a^2(X)$ | *abc*, *a* | (1.b) | 12 |
| 5. | 3 2 1 | *abc*, *ab*, *a* | $S_a^2(X)$ | *abc*, *ab*, *a* | (1.b) | 24 |
| 6. | 3 2 1 | *abc*, *ad*, *a* | $S_a^2(X)$ | *abc*, *ad*, *a* | (1.b) | 12 |
| 7. | 3 2 2 1 | *abc*, *ab*, *ac*, *a* | $S_a^2(X)$ | *abc*, *ab*, *ac*, *a* | (1.b) | 12 |
| 8. | 3 3 2 1 | *abc*, *abd*, *ab*, *a* | $S_a^2(X)$ | *abc*, *abd*, *ab*, *a* | (1.b) | 12 |
| 9. | 3 3 2 2 1 | *abc*, *abd*, *ab*, *ac*, *a* | $S_a^2(X)$ | *abc*, *abd*, *ab*, *ac*, *a* | (1.b) | 24 |
| 10. | 3 3 3 2 2 2 1 | *abc*, *abd*, *acd*, *ab*, *ac*, *ad*, *a* | $S_a^2(X)$ | *abc*, *abd*, *acd*, *ab*, *ac*, *ad*, *a* | (1.b) | 4 |
| 11. | 2 | *ab* | $S_a^2(X)$ | $\Delta_b^a$ | (1.e) | 12 |
| 12. | 3 2 | *abc*, *ab* | $S_a^2(X)$ | $\Delta_b^a$, *abc* | (1.l) | 24 |
| 13. | 3 3 2 | *abc*, *abd*, *ab* | $S_a^2(X)$ | $\Delta_b^a$, *abc*, *abd*, *ab* | (1.l) | 12 |
| 14. | 3 | *abc* | $S_a^2(X)$ | $\Delta^a$, *abc* | (1.m) | 12 |
| 15. | $\varnothing$ | $\varnothing$ | $S_a^2(X) \cup S_b^2(X)$ | $\Delta^{ab}$ | (2.a) | 6 |
| 16. | 3 3 2 | *abc*, *abd*, *ab* | $S_a^2(X) \cup S_b^2(X)$ | *abc*, *abd*, *ab* | (2.b) | 6 |
| 17. | 3 | *abc* | $S_a^2(X) \cup S_b^2(X)$ | $\Delta^{ab}$, *abc* | (2.j) | 12 |
| 18. | $\varnothing$ | $\varnothing$ | $S_a^2(X) \cup S_b^2(X) \cup S_c^2(X)$ | *abcd* [=$\Delta^{abc}$, *abcd*] | (*n*,a) | 1 |
| 19. | 3 | *abc* | $S_a^2(X) \cup S_b^2(X) \cup S_c^2(X)$ | *abc* [=$\Delta^{abc}$, *abc*] | (*n*-1.b)=<br>(3.-)<br>as in (1.m), (2.j) | 4 |
| Total $d_0^{(3)\backslash(2)}(4) = d_{\neg 0}^{(2)}(4) =$ | | | | | | 209=209 |
| | | | | | | |

**Table 3.4.** $n = 5, X = abcde$, $S_a^3(X) = \{bcd, bce, bde, cde, bc, bd, be, cd, ce, de, b, c, d, e, \varnothing\}, \Delta^a = \{a, ab, ac, ad, ae, abc, abd, abe, acd, ace, ade\},$ $\Delta_b^a = \{a, ac, ad, ae, acd, ace, ade\}, \Delta_{bc}^a = \{a, ab, ac, ad, ae, abd, abe, acd, ace, ade\}, \Delta_{bcd}^a = \varnothing, \Delta^{ab} = \{ab, abc, abd, abe\}, \Delta_c^{ab} = \{ab, abd, abe\},$ $\Delta_{cd}^{ab} = \varnothing, \Delta^{abc} = \{abc\}, \Delta^{abcd} = \varnothing$

| No. | $\mathfrak{G}_0^{(4)\backslash(3)}(X)$ | | | $\mathfrak{G}_{\neg 0}^{(3)}(X)$ | ρ, (-) | Count |
|---|---|---|---|---|---|---|
| | $\tau(\mathbf{V} \setminus \{X\})$ | $\mathbf{V} \setminus \{X\}$ | **P** | | | |
| 1. | $\varnothing$ | $\varnothing$[††] | $S_a^3(X)$ | $\Delta^a$ [‡‡] | (1.a) | 5 |
| 2.*k*<br>$0 \le k \le 4$ | $\underset{k}{2...2}\ 1$ | $a\delta_0, a\delta_1, ..., a\delta_k \mid$<br>$\delta_0 = a, \delta_1 = b, \delta_2 = c, \delta_3 = d, \delta_4 = e$ | $S_a^3(X)$ | **V** | (1.b) | |
| 3.*k*<br>$0 \le k \le 4$ | $3\ \underset{k}{2...2}\ 1$ | $abc, a\delta_0, a\delta_1, ..., a\delta_k \mid$<br>$\delta_0 = a, \delta_1 = b, \delta_2 = c, \delta_3 = d, \delta_4 = e$ | $S_a^3(X)$ | **V** | (1.b) | |
| 4.k<br>$0 \le k \le 4$ | $3\ 3\ \underset{k}{2...2}\ 1$ | $abc, ade, a\delta_0, a\delta_1, ..., a\delta_k \mid$<br>$\delta_0 = a, \delta_1 = b, \delta_2 = c, \delta_3 = d, \delta_4 = e$ | $S_a^3(X)$ | **V** | (1.b) | |
| 5.*k*<br>$0 \le k \le 3$ | $3\ 3\ 2\ \underset{k}{2...2}\ 1$ | $abc, abd, ab, a\delta_0, a\delta_1, ..., a\delta_k \mid$<br>$\delta_0 = a, \delta_1 = c, \delta_2 = d, \delta_3 = e$ | $S_a^3(X)$ | **V** | (1.b) | |
| 6.*k*<br>$0 \le k \le 3$ | $3\ 3\ 3\ 2\ \underset{k}{2...2}\ 1$ | $abc, abd, abe, ab, a\delta_0, a\delta_1, ..., a\delta_k \mid$<br>$\delta_0 = a, \delta_1 = c, \delta_2 = d, \delta_3 = e$ | $S_a^3(X)$ | **V** | (1.b) | |
| 7.*k*<br>$0 \le k \le 2$ | $3\ 3\ 3\ 2\ 2\ \underset{k}{2...2}\ 1$ | $abc, abd, ace, ab, ac, a\delta_0, a\delta_1, ..., a\delta_k \mid$<br>$\delta_0 = a, \delta_1 = d, \delta_2 = e$ | $S_a^3(X)$ | **V** | (1.b) | |

[††] Here and below in this column, it is assumed that $X \in \mathbf{V}$.

[‡‡] Here and below in this column: (1) the carrier $X$ is omitted except in row 63; (2) the set $\Delta_{\bullet}^{\bullet}$ is included in $\mathfrak{G}_{\neg 0}^{(3)}(X)$ as a subset rather than as an element.

| | | | | | | |
|---|---|---|---|---|---|---|
| 8.$k$<br>$0 \le k \le 4$ | $4\ \underset{k}{2...2}\ 1$ | $abcd, a\delta_0, a\delta_1, ..., a\delta_k \mid$<br>$\delta_0 = a, \delta_1 = b, \delta_2 = c, \delta_3 = d, \delta_4 = e$ | $S_a^3(X)$ | **V** | (1.b) | |
| 9.$k$<br>$0 \le k \le 4$ | $4\ 3\ \underset{k}{2...2}\ 1$ | $abcd, abc, a\delta_0, a\delta_1, ..., a\delta_k \mid$<br>$\delta_0 = a, \delta_1 = b, \delta_2 = c, \delta_3 = d, \delta_4 = e$ | $S_a^3(X)$ | **V** | (1.b) | |
| 10. $k$<br>$0 \le k \le 3$ | $4\ 3\ 2\ \underset{k}{2...2}\ 1$ | $abcd, abe, ab, a\delta_0, a\delta_1, ..., a\delta_k \mid$<br>$\delta_0 = a, \delta_1 = c, \delta_2 = d, \delta_3 = e$ | $S_a^3(X)$ | **V** | (1.b) | |
| 11. $k$<br>$0 \le k \le 3$ | $4\ 3\ 3\ 2\ \underset{k}{2...2}\ 1$ | $abcd, abc, abd, ab, a\delta_0, a\delta_1, ..., a\delta_k \mid$<br>$\delta_0 = a, \delta_1 = c, \delta_2 = d, \delta_3 = e$ | $S_a^3(X)$ | **V** | (1.b) | |
| 12. $k$<br>$0 \le k \le 3$ | $4\ 3\ 3\ 2\ \underset{k}{2...2}\ 1$ | $abcd, abc, abe, ab, a\delta_0, a\delta_1, ..., a\delta_k \mid$<br>$\delta_0 = a, \delta_1 = c, \delta_2 = d, \delta_3 = e$ | $S_a^3(X)$ | **V** | (1.b) | |
| 13. $k$<br>$0 \le k \le 2$ | $4\ 3\ 3\ 2\ 2\ \underset{k}{2...2}\ 1$ | $abcd, abc, ade, ab, ad, a\delta_0, a\delta_1, ..., a\delta_k \mid$<br>$\delta_0 = a, \delta_1 = c, \delta_2 = e$ | $S_a^3(X)$ | **V** | (1.b) | |
| 14. $k$<br>$0 \le k \le 1$ | $4\ 3\ 3\ 2\ 2\ 2\ \underset{k}{2...2}\ 1$ | $abcd, abe, ace, ab, ac, ae, a\delta_0, a\delta_1 \mid$<br>$\delta_0 = a, \delta_1 = d$ | $S_a^3(X)$ | **V** | (1.b) | |
| 15. $k$<br>$0 \le k \le 3$ | $4\ 3\ 3\ 3\ 2\ \underset{k}{2...2}\ 1$ | $abcd, abc, abd, abe, ab, a\delta_0, a\delta_1, ..., a\delta_k \mid$<br>$\delta_0 = a, \delta_1 = c, \delta_2 = d, \delta_3 = e$ | $S_a^3(X)$ | **V** | (1.b) | |
| 16. $k$<br>$0 \le k \le 2$ | $4\ 3\ 3\ 3\ 2\ 2\ \underset{k}{2...2}\ 1$ | $abcd, abc, abd, ace, ab, ac, a\delta_0, a\delta_1, ..., a\delta_k \mid$<br>$\delta_0 = a, \delta_1 = d, \delta_2 = e$ | $S_a^3(X)$ | **V** | (1.b) | |
| 17. $k$<br>$0 \le k \le 1$ | $4\ 3\ 3\ 3\ 2\ 2\ 2\ \underset{k}{2...2}\ 1$ | $abcd, abe, ace, acd, ab, ac, ae, a\delta_0, a\delta_1, ..., a\delta_k \mid$<br>$\delta_0 = a, \delta_1 = d$ | $S_a^3(X)$ | **V** | (1.b) | |
| 18. | $4\ 3\ 3\ 3\ 2\ 2\ 2\ 2\ 1$ | $abcd, abe, ace, ade, ab, ac, ad, ae, a$ | $S_a^3(X)$ | **V** | (1.b) | |
| 19. $k$<br>$0 \le k \le 4$ | $4\ 4\ 3\ \underset{k}{2...2}\ 1$ | $abcd, abce, abc, a\delta_0, a\delta_1, ..., a\delta_k \mid$<br>$\delta_0 = a, \delta_1 = b, \delta_2 = c, \delta_3 = d, \delta_4 = e$ | $S_a^3(X)$ | **V** | (1.b) | |
| 20. $k$<br>$0 \le k \le 3$ | $4\ 4\ 3\ 3\ 2\ \underset{k}{2...2}\ 1$ | $abcd, abce, abc, abd, ab, a\delta_0, a\delta_1, ..., a\delta_k \mid$<br>$\delta_0 = a, \delta_1 = c, \delta_2 = d, \delta_3 = e$ | $S_a^3(X)$ | **V** | (1.b) | |
| 21. $k$ <br> $0 \le k \le 2$ | $4\ 4\ 3\ 3\ \hookleftarrow$ <br> $2\ 2\ \underset{k}{2...2}\ 1$ | $abcd, abce, abc, ade, ad, ae, a\delta_0, a\delta_1, ..., a\delta_k \mid$ <br> $\delta_0 = a, \delta_1 = b, \delta_2 = c$ | $S_a^3(X)$ | **V** | (1.b) | |
| 22. $k$ <br> $0 \le k \le 3$ | $4\ 4\ 3\ 3\ 3\ \hookleftarrow$ <br> $2\ \underset{k}{2...2}\ 1$ | $abcd, abce, abc, abd, abe, ab, a\delta_0, a\delta_1, ..., a\delta_k \mid$ <br> $\delta_0 = a, \delta_1 = c, \delta_2 = d, \delta_3 = e$ | $S_a^3(X)$ | **V** | (1.b) | |
| 23. $k$ <br> $0 \le k \le 2$ | $4\ 4\ 3\ 3\ 3\ \hookleftarrow$ <br> $2\ 2\ \underset{k}{2...2}\ 1$ | $abcd, abce, abc, abd, ace, ab, ac, a\delta_0, a\delta_1, ..., a\delta_k \mid$ <br> $\delta_0 = a, \delta_1 = d, \delta_2 = e$ | $S_a^3(X)$ | **V** | (1.b) | |
| 24. $k$ <br> $0 \le k \le 1$ | $4\ 4\ 3\ 3\ 3\ \hookleftarrow$ <br> $2\ 2\ 2\ \underset{k}{2...2}\ 1$ | $abcd, abce, abc, abd, ade, ab, ad, ae, a\delta_0, a\delta_1, ..., a\delta_k \mid$ <br> $\delta_0 = a, \delta_1 = c$ | $S_a^3(X)$ | **V** | (1.b) | |
| 25. | | | | | | |
| 26. | 2 | *ab* | $S_a^3(X)$ | $\Delta_b^a$, *ab* | (1.c) | |
| 27. | 3 2 | *abc, ab* | $S_a^3(X)$ | $\Delta_b^a$, *abc, ab* | (1.c) | |
| 28. | 3 3 2 | *abc, abd, ab* | $S_a^3(X)$ | $\Delta_b^a$, *abe* | (1.d) | |
| 29. | 3 3 3 2 | *abc, abd, abe, ab* | $S_a^3(X)$ | $\Delta_b^a$ | (1.e) | |
| 30. | 4 2 | *abcd, ab* | $S_a^3(X)$ | $\Delta_b^a$, *abcd, ab* | (1.j) | |
| 31. | 4 3 2 | *abcd, abc, ab* | $S_a^3(X)$ | $\Delta_b^a$, *abcd, abc, ab* | (1.j) | |
| 32. | 4 3 2 | *abde, abc, ab* | $S_a^3(X)$ | $\Delta_b^a$, *abde, abc, ab* | (1.j) | |
| 33. | 4 3 3 2 | *abcd, abc, abd, ab* | $S_a^3(X)$ | $\Delta_b^a$, *abcd, abc, abd, ab* [= $\Delta_{be}^a$, *abcd*] | (1.k) = | |
| 34. | 4 3 3 2 | *abce, abc, abd, ab* | $S_a^3(X)$ | $\Delta_b^a$, *abce, abc* [= $\Delta_{be}^a$, *abce* \ *abd* ] | (1.k) = | |
| 35. | 4 3 3 3 2 | *abcd, abc, abd, abe, ab* | $S_a^3(X)$ | $\Delta_b^a$, *abcd* | (1.l) | |
| 36. | 4 4 3 2 | *abcd*, *abce*, *abc*, *ab* | $S_a^3(X)$ | $\Delta_b^a$, *abcd*, *abce*, *abc*, *ab* | (1.j) | |
| 37. | 4 4 3 3 2 | *abcd*, *abce*, *abc*, *abd*, *ab* | $S_a^3(X)$ | $\Delta_b^a$, *abcd*, *abce*, *abc*, *abd*, *ab* [= $\Delta_{be}^a$, *abcd*, *abce*] | (1.k) | |
| 38. | 4 4 3 3 3 2 | *abcd*, *abce*, *abc*, *abd*, *abe*, *ab* | $S_a^3(X)$ | $\Delta_b^a$, *abcd*, *abce*, *abc* | (1.l) | |
| 39. | 4 4 4 3 3 3 2 | *abcd*, *abce*, *abde*, *abc*, *abd*, *abe*, *ab* | $S_a^3(X)$ | $\Delta_b^a$, *abcd*, *abce*, *abde*, *abc*, *abd*, *abe*, *ab* [= $\Delta_{be}^a$, *abcd*, *abce*, *abde*, *abe*] | (1.l) | |
| 40. | | | | | | |
| 41. | 3 | *abc* | $S_a^3(X)$ | $\Delta_{bc}^a$ | (1.h) | |
| 42. | 4 3 | *abcd*, *abc* | $S_a^3(X)$ | $\Delta_{bc}^a$, *abcd*<br>*No abde* | (1.n) as in (1.h), (1.l) | |
| 43. | 4 4 3 | *abcd*, *abce*, *abc* | $S_a^3(X)$ | $\Delta_{bc}^a$, *abcd*, *abce*, *abc* | (1.n) as in (1.h), (1.l) | |
| 44. | | | | | | |
| 45. | 4 | *abcd* | $S_a^3(X)$ | $\Delta^a$, *abcd* | (1.m) | |
| 46. | | | | | | |
| 47. | $\varnothing$ | $\varnothing$ | $S_a^3(X) \cup S_b^3(X)$ | $\Delta^{ab}$ | (2.a) | |
| 48. | 2 | *ab* | $S_a^3(X) \cup S_b^3(X)$ | *ab* = **V** | (2.b) | |
| 49. | 3 2 | *abc*, *ab* | $S_a^3(X) \cup S_b^3(X)$ | *abc*, *ab* = **V** | (2.b) | |
| 50. | 4 3 2 | *abcd, abc, ab* | $S_a^3(X) \cup S_b^3(X)$ | *abcd, abc, ab* **= V** | (2.b) | |
| 51. | 4 4 3 2 | *abcd, abce, abc, ab* | $S_a^3(X) \cup S_b^3(X)$ | *abcd, abce, abc, ab***= V** | (2.b) | |
| 52. | | | | | | |
| 53. | 3 | *abc* | $S_a^3(X) \cup S_b^3(X)$ | $\Delta_c^{ab}$ | (2.e) | |
| 54. | 4 3 | *abcd, abc* | $S_a^3(X) \cup S_b^3(X)$ | $\Delta_c^{ab}$, *abcd* | (2.i) | |
| 55. | 4 4 3 | *abcd, abce, abc* | $S_a^3(X) \cup S_b^3(X)$ | $\Delta_c^{ab}$, *abcd, abce, abc* | (2.i) | |
| 56. | | | | | | |
| 57. | 4 | *abcd* | $S_a^3(X) \cup S_b^3(X)$ | $\Delta^{ab}$, *abcd* | (2.j) | |
| 58. | | | | | | |
| 59. | $\varnothing$ | $\varnothing$ | $S_a^3(X) \cup S_b^3(X) \cup$<br>$\cup S_c^3(X)$ | *abc* = $\Delta^{abc}$ | (3.-) as in (1.a), (2.a) | |
| 60. | 4 | *abcd* | $S_a^3(X) \cup S_b^3(X) \cup$<br>$\cup S_c^3(X)$ | $\Delta^{abc}$, *abcd* | (3.-) as in (1.m), (2.j) | |
| 61. | 4 4 3 | *abcd, abce, abc* | $S_a^3(X) \cup S_b^3(X) \cup$<br>$\cup S_c^3(X)$ | *abcd, abce, abc* | (3.-) as in (1.b), (2.b) | |
| 62. | | | | | | |
| 63. | $\varnothing$ | $\varnothing$ | $S_a^3(X) \cup S_b^3(X) \cup$<br>$\cup S_c^3(X) \cup S_d^3(X)$ | *abcde* [= $\Delta^{abcd}$, *abcde*] | (*n*,a) | |
| 64. | 4 | *abcd* | $S_a^3(X) \cup S_b^3(X) \cup$<br>$\cup S_c^3(X) \cup S_d^3(X)$ | *abcd* [= $\Delta^{abcd}$, *abcd*] | (*n*-1.b)= (3.-) | 5 |
| | | | | | as in (1.m), (2.j) | |
| Total $d_{0}^{(4)\backslash(3)}(5) = d_{\neg 0}^{(3)}(5) =$ | | | | | | (=11 851) |
| | | | | | | |

# СТАЦИОНАРНОСТЬ ПО АРНОСТИ КОЛИЧЕСТВА ВЫПУКЛЫХ СТРУКТУР И ЕЁ СВЯЗЬ С УСЛОВИЕМ ЗАЗЕМЛЕНИЯ

А.М. Дуллиев *, Д.Д. Наумихин *

07 декабря 2026 г.

## Аннотация

В работе рассматриваются числовые последовательности, получаемые перечислением $N$-арных выпуклых структур на конечных носителях. Показано, что для некоторых из них выполняется свойство стационарности по арности выпуклости. Обнаружена и обоснована связь между начальным моментом стабилизации последовательности со свойством заземления. Эта связь проиллюстрировано несколькими конкретными примерами на носителях с числом элементов 2, 3, 4, 5.

* Кафедра прикладной математики и информатики, Казанский национально-исследовательский технический университет им. А.Н. Туполева, Российская Федерация. E-mail: {dulliev@yandex.ru, dan.naumihin@yandex.ru}.

# 1. Введение

Пусть дано произвольное множество $X$. *Выпуклостью* или *выпуклой структурой* $\mathbf{G}$ в $X$ называется семейство подмножеств в $X$, замкнутое относительно произвольных пересечений своих элементов и содержащее $X$; при этом пара $\left(X, \mathbf{G}\right)$ называется *выпуклым пространством или пространством выпуклости (пространством с выпуклостью)*., а множество $X$ – *носителем* выпуклости. Каждой выпуклости взаимно однозначно соответствует *оператор выпуклой оболочки* $\mathbf{g}: 2^X \to 2^X$, удовлетворяющий для любых $A \subset B \subset X$ аксиомам: $A \subset \mathbf{g}A$, $\mathbf{g}A \subset \mathbf{g}B$, $\mathbf{gg}A = \mathbf{g}A$; при этом соответствие устанавливается правилами: $\mathbf{g}A = \bigcap\limits_{A \subset B \in \mathbf{G}} B$ и $\mathbf{G} = \{A \subset X : \mathbf{g}A = A\}$. Выпуклость $\mathbf{G}$ называется *N-арной*, если $A \in \mathbf{G} \Leftrightarrow \forall B \subset A \left(|B| \leq N \Rightarrow \mathbf{g}B \subset A\right)$ при $A \subset X$. Будем говорить, что выпуклость $\mathbf{G}$ удовлетворяет *аксиоме заземления* (такую выпуклость будем называть также выпуклостью с *заземлением* или *заземленной выпуклостью* (“grounded convexity”)), если выполняется условие $\varnothing \in \mathbf{G}$.

Основы теории выпуклости довольно подробны освещаются в монографиях В.П. Солтана [1] и M.L.J. van de Vel [2]. Вопросы, связанные с перечислением выпуклых структур различных типов и структур, порожденных выпуклыми, на конечных носителях, изучены весьма слабо. Результаты, полученные на сегодняшний день, в основном сводятся к перечислению (неполному) других известных структур, для которых доказана их эквивалентность некоторым выпуклым структурам и проведено перечисление. Совокупность чисел, каждое из которых равно количеству различных в том или ином смысле выпуклых структур на конечном носителе и зависит от числа его элементов, формирует естественным образом целочисленную последовательность. Такие последовательности исследовались авторами в работе [3]. Было показано, что две последовательности $\left(d^{(N)}(n)\right)_{n \in \mathbb{N}}$ и $\left(d_0^{(N)}(n)\right)_{n \in \mathbb{N}}$, состоящие соответственно из количеств всех *N-арных* выпуклостей и количеств всех заземлённых *N-арных* выпуклостей, связываются между собой биномиальным преобразованием: $d^{(N)}(n) = \sum\limits_{k=0}^{n} C_n^k d_0^{(N)}(n-k)$.

В таблицах 1 и 2 приведены первые члены последовательностей $\left(d^{(N)}(n)\right)_{n \in \mathbb{N}}$ и $\left(d_0^{(N)}(n)\right)_{n \in \mathbb{N}}$, а также идентификаторы этих последовательностей в OEIS. Последовательности A394095, A394616, A395589 были предложены авторами.

**Table 1.1. Number of *N*-ary convexities, $d^{(N)}(n)$**

| $N$ \ $n$ | 0 | 1 | 2 | 3 | 4 | 5 | 6 | OEIS |
|---|---|---|---|---|---|---|---|---|
| **0** | 1 | 2 | 4 | 8 | 16 | 32 | 64 | A000079 |
| **1** | 1 | 2 | 7 | 45 | 500 | 9053 | 257151 | A326878 |
| **2** | 1 | 2 | 7 | 61 | 2271 | 600408 | 1556743050 | - |
| **3** | 1 | 2 | 7 | 61 | 2480 | 1373701 | - | - |
| **4** | 1 | 2 | 7 | 61 | 2480 | 1385552 | - | - |

**Table 1.2. Number of grounded *N*-ary convexities, $d_0^{(N)}(n)$**

| $N$ \ $n$ | 0 | 1 | 2 | 3 | 4 | 5 | 6 | OEIS |
|---|---|---|---|---|---|---|---|---|
| **0** | 1 | 1 | 1 | 1 | 1 | 1 | 1 | A000012 |
| **1** | 1 | 1 | 4 | 29 | 355 | 6942 | 209527 | A000798 |
| **2** | 1 | 1 | 4 | 45 | 2062 | 589602 | 1553173541 | A364656 |
| **3** | 1 | 1 | 4 | 45 | 2271 | 1361850 | - | A395658 |
| **4** | 1 | 1 | 4 | 45 | 2271 | 1373701 | - | - |

Анализ этих таблиц по столбцам выявляет две закономерности: (1) стационарность по арности $N$ последовательностей чисел $d^{(N)}(n)$ и $d_0^{(N)}(n)$, начиная с номера $N_0 = n-1$, (2) при $n \geq 2$ условие заземления смещает вверх начальное значение стабилизации последовательности $\left(d^{(N)}(n)\right)_{N \in \mathbb{N}}$ с $d^{(n-1)}(n)$ на $d^{(n-2)}(n)$ с последующим сдвигом хвоста последовательности вниз и пересчетом первых $n-2$ членов, а именно, имеет место равенство $d^{(n-2)}(n) = d_0^{(n-1)}(n)$. В настоящей работе авторами приводится обоснование указанных закономерностей, при этом для второй из них соответствующее доказательство проиллюстрировано несколькими конкретными примерами на носителях с числом элементов 2, 3, 4, 5.

## 2. Стационарность по арности количества выпуклых структур и её связь с условием заземления

Всюду ниже считается, что множество $X$, на котором задана выпуклость $\mathbf{G}$, содержит ровно $n \in \mathbb{N}$ элементов. Будем использовать следующие обозначения: $\sqcup$ – теоретико-множественное объединение множеств в предположении, что они все попарно не пересекаются, $|\cdot|$ – число элементов множества; $\mathfrak{G}(X)$, $\mathfrak{G}^{(N)}(X)$ – семейство всех выпуклостей и всех $N$-арных выпуклостей в $X$; $\mathfrak{G}_0^{(N)}(X), \mathfrak{G}_{\neg 0}^{(N)}(X) := \mathfrak{G}^{(N)}(X) \setminus \mathfrak{G}_0^{(N)}(X)$ – семейство всех $N$-арных выпуклостей в $X$, для которых условие заземления соответственно выполняется и не выполняется; $\mathfrak{G}^{(N)\setminus(M)}(X) := \mathfrak{G}^{(N)}(X) \setminus \mathfrak{G}^{(M)}(X)$ – семейство всех $N$-арных выпуклостей в $X$, не являющихся $M$-арными, $M \leq N$; $d^{(N)}(n) := \left|\mathfrak{G}^{(N)}(X)\right|, d^{(N)\setminus(M)}(n) := \left|\mathfrak{G}^{(N)\setminus(M)}(X)\right|$; аналогично определяются $\mathfrak{G}_{\sigma}^{(N)\setminus(M)}(X)$ и числа $d_{\sigma}^{(N)}(n), d_{\sigma}^{(N)\setminus(M)}(n), \sigma \in \{0, \neg 0\}$; если $n \geq 2$, то для $a \in X$ полагаем $S_a^{n-2}(X) := \left\{B \subset X \mid a \notin B, |B| \leq n-2\right\}$, в остальных случаях считаем $S_a^{n-2}(X) := \varnothing$. Для конечного непустого множества $\mathbf{A} \subset 2^X$ через $\mathbf{c}(\mathbf{A})$ обозначаем наименьшую по включению выпуклость, содержащую $\mathbf{A}$; ясно, что $\mathbf{c}(\mathbf{A}) = \bigcap\limits_{\mathbf{A} \subset \mathbf{G} \in \mathfrak{G}(X)} \mathbf{G}$. Для произвольной выпуклости $\mathbf{V} \in \mathfrak{G}(X)$ через $C(\mathbf{V})$ обозначаем наименьшее по включению множество, ей принадлежащее; ясно, что $C(\mathbf{V}) = \bigcap\limits_{A \in \mathbf{V}} A$. Без особых оговорок считаем, что $\left\{\delta_1, \ldots, \delta_k\right\} = \varnothing$ при $k \leq 0$, в частности, при $k = 0$ имеем: $\left\{a, b, \delta_1, \ldots, \delta_k\right\} = \left\{a, b\right\} \cup \left\{\delta_1, \ldots, \delta_k\right\} = \left\{a, b\right\}$.

**Лемма 1.** *Для любого* $n \geq 1$ *всякая* $n$*-арная выпуклость* $\mathbf{G}$ *в* $X$ *является* $(n-1)$*-арной.*

**Доказательство.** Пусть $\mathbf{G}$ – произвольная $n$-арная выпуклость и $A \subset X$ – произвольное множество такое, что $\mathbf{g}\,B \subset A$ для любого множества $B \subset A$, содержащего не более чем $n$-1 элементов. Ясно, что при $|A| \leq n-1$ для любого $B \subset A, |B| \leq n$, имеем $\mathbf{g}\,B \subset A$, следовательно, $A \in \mathbf{G}$ ввиду $n$-арности выпуклости $\mathbf{G}$. Если $|A| = n$, т.е. $A = X$, то $\mathbf{g}\,A \subset A$ и снова $\mathbf{g}\,B \subset A$ для любого $B \subset A, |B| \leq n$, а значит, $A \in \mathbf{G}$. Таким образом, выпуклость $\mathbf{G}$ является $(n-1)$-арной. ■

**Лемма 2.** *Для любого* $n \in \mathbb{N}$ *всякая выпуклость* $\mathbf{G}$ *в* $X$ *является* $n$*-арной.*

**Доказательство.** Пусть $A \subset X$ – произвольное множество такое, что $\mathbf{g}\,B \subset A$ для любого множества $B \subset A$, содержащего не более чем $n$ элементов. Поскольку $|A| \leq n$, то положив $B = A$, имеем включение $\mathbf{g}\,A \subset A$, откуда по свойству выпуклой оболочки $\mathbf{g}$ получаем равенство $\mathbf{g}\,A = A$, т.е. $A \in \mathbf{G}$. Но это означает, что выпуклость $\mathbf{G}$ является $n$-арной. ■

**Лемма 3 [ref].** *Для любых* $N, M \in \mathbb{N}, N \leq M$, *всякая* $N$*-арная выпуклость* $\mathbf{G}$ *является* $M$*-арной.*

**Предложение 1.** *При любом целом* $n \in \mathbb{N}$ *последовательность* $\left(d^{(N)}(n)\right)_{N \in \mathbb{N}}$ *является стационарной, причем*

*(iii) если* $n = 0$*, то все члены этой последовательности совпадают;*

*(iv) если* $n \geq 1$*, то начальный номер* $N_0$ *совпадения членов этой последовательности удовлетворяет условию* $N_0 \leq n-1$*, иными словами, имеет место следующая цепочка равенств*

$$d^{(n-1)}(n) = d^{(n)}(n) = d^{(n+1)}(n) = \ldots. \qquad (*)$$

**Доказательство.** Утверждение (i) очевидно, поэтому установим только (ii). Из леммы 1 вытекает включение $\mathfrak{G}^{(n)}(X) \subset \mathfrak{G}^{(n-1)}(X)$ , а обратное к нему – из леммы 3. Отсюда имеем равенство $d^{(n-1)}(n) = d^{(n)}(n)$ . Остальные равенства в (*) получаются аналогично из лемм 2 и 3. ■

**Предложение 2.** *При любом целом* $n \geq 2$ *имеет место следующее равенство*

$$d^{(n-2)}(n) = d_{0}^{(n-1)}(n). \qquad (**)$$

**Доказательство.** Заметим, что

$$d^{(n-2)}(n) = d_{0}^{(n-2)}(n) + d_{\neg 0}^{(n-2)}(n).$$

Следовательно, доказываемое равенство (*) эквивалентно следующему

$$d_{\neg 0}^{(n-2)}(n) = d_{0}^{(n-1)}(n) - d_{0}^{(n-2)}(n),$$

а поскольку

$$d_{0}^{(n-1)}(n) - d_{0}^{(n-2)}(n) = d_{0}^{(n-1)\backslash(n-2)}(n),$$

оно равносильно равенству

$$d_{\neg 0}^{(n-2)}(n) = d_{0}^{(n-1)\backslash(n-2)}(n), \qquad (**)$$

которое мы и докажем, построив взаимно однозначное соответствие φ между $\mathfrak{G}_{0}^{(n-1)\backslash(n-2)}(X)$ и $\mathfrak{G}_{\neg 0}^{(n-2)}(X)$.

Возьмем произвольную выпуклость $\mathbf{G} \in \mathfrak{G}_{0}^{(n-1)\backslash(n-2)}(X)$ (дополнить рассуждения рассмотрением крайних случаев для **G**) и положим

$$R := \left\{ a \in X \mid S_a^{n-2}(X) \subset \mathbf{G}, X \setminus \{a\} \notin \mathbf{G} \right\}, \; \rho := |R|, \; \mathbf{P} := \bigcup_{a \in R} S_a^{n-2}(X),$$

$$\Delta^a := \left\{ \left\{ a, \delta_1, \ldots, \delta_k \right\} \mid \delta_i \in X \setminus \{a\}, 1 \leq i \leq k; 0 \leq k \leq n-3 \right\},$$

$$\Delta_b^a := \left\{ \left\{ a, \delta_1, \ldots, \delta_k \right\} \mid \delta_i \in X \setminus \{a, b\}, 1 \leq i \leq k; 0 \leq k \leq n-3; n \geq 4 \right\},$$

$$\Delta^{a}_{bc} := \left\{\left\{a,\delta_1,...,\delta_k\right\} \mid \delta_i,\delta_j \in X \setminus \{a\}, \{\delta_i,\delta_j\} \neq \{b,c\}, 1 \leq i, j \leq k; 0 \leq k \leq n-3; n \geq 5\right\},$$

$$\Delta^{ab} := \left\{\left\{a,b,\delta_1,...,\delta_k\right\} \mid \delta_i \in X \setminus \{a,b\}, 1 \leq i \leq k; 0 \leq k \leq n-4; n \geq 4\right\},$$

$$\Delta^{ab}_{c} := \left\{\left\{a,b,\delta_1,...,\delta_k\right\} \mid \delta_i \in X \setminus \{a,b,c\}, 1 \leq i \leq k; 0 \leq k \leq n-4; n \geq 5\right\},$$

Выпуклость $\mathbf{G}' = \varphi(\mathbf{G}) \in \mathfrak{G}^{(n-2)}_{\neg 0}(X)$ будет строиться по нижеперечисленным правилам, определяемым в зависимости от того, какие значения принимают $\rho$ и $n$, причем договоримся, что при появлении коллизии двух правил (равенство значений $\rho$) предпочтение отдается тому из них, которое расположен ниже по списку.

$(\rho = 0)$ : Этот случай невозможен, ибо нарушается условие для выпуклости $\mathbf{G}$ быть $n$-1-арной, но не ($n$-2)-арной.

$(\rho = 1)$ :

$(n \geq 3)$ :

(1.а) $\mathbf{G} = \left\{X\right\} \cup S^{n-2}_a(X) \mapsto \mathbf{G}' = \left\{X\right\} \cup \Delta^a$;

(1.б) $\mathbf{G} = \mathbf{V} \sqcup S^{n-2}_a(X) \mapsto \mathbf{G}' = \mathbf{V}$, где $\mathbf{V}$ – произвольная выпуклость из $\mathfrak{G}^{(n-2)}_{\neg 0}(X)$ такая, что $C(\mathbf{V}) = \{a\}$, т.е. $\{a\} \in \mathbf{V}$ (заметим, что выпуклости $\mathbf{V}$, увеличивающие $\rho$ для $\mathbf{G}$, здесь исключаются);

$(n \geq 4)$ :

(1.в) $\mathbf{G} = \mathbf{V} \sqcup S^{n-2}_a(X) \mapsto \mathbf{G}' = \mathbf{V} \cup \Delta^{a}_{b}$, где $\mathbf{V}$ – произвольная выпуклость из $\mathfrak{G}^{(n-2)}_{\neg 0}(X)$ такая, что $C(\mathbf{V}) = \{a,b\}$ (т.е. $\{a,b\} \in \mathbf{V}$, $\{a\} \notin \mathbf{V}$) и она *не содержит два или более* элементов вида $\left\{a,b,\delta_1,...,\delta_k\right\}$ и *все* элементы вида $\left\{a,b,\delta_1,...,\delta_{k+1}\right\}$, $\delta_i \in X \setminus \{a,b\}$, $1 \leq i \leq k+1$, $k = n-4$, $\delta_i \neq \delta_j$ при $i \neq j$;

Отметим, что ввиду определения $\sqcup$ выполнение равенства $C(\mathbf{V}) = \{a,b\}$ будет равносильно выполнению условия: $\{a,b\} \in \mathbf{V}$ и $\{a\} \notin \mathbf{V}$); аналогичное замечание также применимо и к другим пунктам.

(1.г) $\mathbf{G} = \mathbf{V} \sqcup S^{n-2}_a(X) \mapsto \mathbf{G}' = \{X\} \cup \Delta^{a}_{b} \cup$

$\cup \left\{\left\{a,b,\delta_1,...,\delta_k\right\} \notin \mathbf{V} \mid \delta_i \in X \setminus \{a,b\}, 1 \leq i \leq k, k = n-4; \delta_i \neq \delta_j, i \neq j\right\}$, где $\mathbf{V}$ – произвольная выпуклость из $\mathfrak{G}^{(n-2)}_{\neg 0}(X)$ такая, что $C(\mathbf{V}) = \{a,b\}$ (т.е. $\{a,b\} \in \mathbf{V}$, $\{a\} \notin \mathbf{V}$) и она *не содержит ровно один* элемент вида $\left\{a,b,\delta_1,...,\delta_k\right\}$ и *все* элементы вида $\left\{a,b,\delta_1,...,\delta_{k+1}\right\}$, $\delta_i \in X \setminus \{a,b\}$, $1 \leq i \leq k+1$, $k = n-4$, $\delta_i \neq \delta_j$ при $i \neq j$ ;

(1.д) $\mathbf{G} = \mathbf{V} \sqcup S_a^{n-2}(X) \mapsto \mathbf{G}' = \{X\} \cup \Delta_b^a$, где $\mathbf{V}$ – произвольная выпуклость из $\mathfrak{G}_{\neg 0}^{(n-2)}(X)$ такая, что $C(\mathbf{V}) = \{a,b\}$ (т.е. $\{a,b\} \in \mathbf{V}$, $\{a\} \notin \mathbf{V}$) и она *содержит все* элементы вида $\left\{a,b,\delta_1,...,\delta_k\right\}$ и *не содержит все* элементы вида $\left\{a,b,\delta_1,...,\delta_{k+1}\right\}$, $\delta_i \in X \setminus \{a,b\}$, $1 \le i \le k+1$, $k = n-4$, $\delta_i \ne \delta_j$ при $i \ne j$;

$(n \ge 5)$:

(1.е) $\mathbf{G} = \mathbf{V} \sqcup S_a^{n-2}(X) \mapsto \mathbf{G}' = \mathbf{V} \cup \Delta_{bc}^a$, где $\mathbf{V}$ – произвольная выпуклость из $\mathfrak{G}_{\neg 0}^{(n-2)}(X)$ такая, что $C(\mathbf{V}) = \{a,b,c\}$ (т.е. $\{a,b,c\} \in \mathbf{V}$, $\{a\},\{a,\delta\} \notin \mathbf{V}$, $\delta \ne a$) и она *не содержит два или более* элементов вида $\left\{a,b,c,\delta_1,...,\delta_k\right\}$ и *все* элементы вида $\left\{a,b,c,\delta_1,...,\delta_{k+1}\right\}$, $\delta_i \in X \setminus \{a,b,c\}$, $1 \le i \le k+1$, $k = n-5$, $\delta_i \ne \delta_j$ при $i \ne j$;

(1.ж) $\mathbf{G} = \mathbf{V} \sqcup S_a^{n-2}(X) \mapsto \mathbf{G}' = \{X\} \cup \Delta_{bc}^a \cup$ $\cup \left\{\left\{a,b,c,\delta_1,...,\delta_k\right\} \notin \mathbf{V} \mid \delta_i \in X \setminus \{a,b,c\}, 1 \le i \le k, k = n-5; \delta_i \ne \delta_j, i \ne j\right\}$, где $\mathbf{V}$ – произвольная выпуклость из $\mathfrak{G}_{\neg 0}^{(n-2)}(X)$ такая, что $C(\mathbf{V}) = \{a,b,c\}$ (т.е. $\{a,b,c\} \in \mathbf{V}$, $\{a\},\{a,\delta\} \notin \mathbf{V}$, $\delta \ne a$) и она *не содержит ровно один* элемент вида $\left\{a,b,c,\delta_1,...,\delta_k\right\}$ и *все* элементы вида $\left\{a,b,c,\delta_1,...,\delta_{k+1}\right\}$, $\delta_i \in X \setminus \{a,b,c\}$, $1 \le i \le k+1$, $k = n-5$, $\delta_i \ne \delta_j$ при $i \ne j$;

(1.з) $\mathbf{G} = \mathbf{V} \sqcup S_a^{n-2}(X) \mapsto \mathbf{G}' = \{X\} \cup \Delta_{bc}^a$, где $\mathbf{V}$ – произвольная выпуклость из $\mathfrak{G}_{\neg 0}^{(n-2)}(X)$ такая, что $C(\mathbf{V}) = \{a,b,c\}$ (т.е. $\{a,b,c\} \in \mathbf{V}$, $\{a\},\{a,\delta\} \notin \mathbf{V}$, $\delta \ne a$) и она содержит *все* элементы вида $\left\{a,b,c,\delta_1,...,\delta_k\right\}$ и *не содержит все* элементы вида $\left\{a,b,c,\delta_1,...,\delta_{k+1}\right\}$, $\delta_i \in X \setminus \{a,b,c\}$, $1 \le i \le k+1$, $k = n-5$, $\delta_i \ne \delta_j$ при $i \ne j$;

(1.и) продолжаем эту процедуру, действуя аналогично пунктам (1.в)–(1.з), до таких множеств $\mathbf{V}$ *включительно*, для которых одновременно выполнены условия:

1°. $\exists \left\{a,\delta_1,...,\delta_k\right\} \in \mathbf{V}$ такой элемент, что $C(\mathbf{V}) = \{a,\delta_1,...,\delta_k\}$ и $\delta_i \in X \setminus \{a\}$, $1 \le i \le k$, $k = n-3$, $\delta_i \ne \delta_j$ при $i \ne j$;

2°. $\forall \left\{a,\delta_1,...,\delta_k\right\} \notin \mathbf{V}$, для которых $\delta_i \in X \setminus \{a\}$, $1 \le i \le k$, $k = n-2$, $\delta_i \ne \delta_j$ при $i \ne j$;

$(n \ge 4)$:

(1.к) $\mathbf{G} = \mathbf{V} \sqcup S_a^{n-2}(X) \mapsto \mathbf{G}' = \mathbf{V} \cup \Delta_b^a$, где $\mathbf{V}$ удовлетворяет тем же условиям, что и в пункте (1.в), но меняется одно условие: $\mathbf{V}$ *содержит* элементы вида

$\left\{a,b,\delta_1,...,\delta_{k+1}\right\}$, $\delta_i \in X \setminus \{a,b\}$, $1 \le i \le k+1$, $k = n-4$, $\delta_i \ne \delta_j$ при $i \ne j$; (этот пункт включить в пункт в)?);

(1.л) $\mathbf{G} = \mathbf{V} \sqcup S_a^{n-2}(X) \mapsto \mathbf{G}' = \Delta\,_b^a \cup$

$\cup\, \mathbf{c}\left\{\left\{a,b,\delta_1,...,\delta_k\right\} \in \mathbf{V} \mid \exists \left\{a,b,\delta_1,...,\delta_{k+1}\right\} \in \mathbf{V}, \left\{a,b,\delta_1,...,\delta_k\right\} \subset \left\{a,b,\delta_1,...,\delta_{k+1}\right\},\right.$

$\left.\delta_i \in X \setminus \{a,b\}, 1 \le i \le k+1, k = n-4; \delta_i \ne \delta_j, i \ne j\right\} \cup$

$\cup\, \mathbf{c}\left\{\left\{a,b,\delta_1,...,\delta_{k+1}\right\} \in \mathbf{V} \mid \delta_i \in X \setminus \{a,b\}, 1 \le i \le k+1, k = n-4; \delta_i \ne \delta_j, i \ne j\right\}$, где $\mathbf{V}$ удовлетворяет тем же условиям, что и в пункте (1.г), но меняется одно условие: $\mathbf{V}$ *содержит* элементы вида $\left\{a,b,\delta_1,...,\delta_{k+1}\right\}$, $\delta_i \in X \setminus \{a,b\}$, $1 \le i \le k+1$, $k = n-4$, $\delta_i \ne \delta_j$ при $i \ne j$; (этот пункт включить в пункт г)?);

(1.м) $\mathbf{G} = \mathbf{V} \sqcup S_a^{n-2}(X) \mapsto \mathbf{G}' = \Delta\,_b^a \cup$

$\cup\, \mathbf{c}\left\{\left\{a,b,\delta_1,...,\delta_{k+1}\right\} \in \mathbf{V} \mid \delta_i \in X \setminus \{a,b\}, 1 \le i \le k+1, k = n-4; \delta_i \ne \delta_j, i \ne j\right\}$, где $\mathbf{V}$ удовлетворяет тем же условиям, что и в пункте (1.д), но меняется одно условие: $\mathbf{V}$ *содержит* элементы вида $\left\{a,b,\delta_1,...,\delta_{k+1}\right\}$, $\delta_i \in X \setminus \{a,b\}$, $1 \le i \le k+1$, $k = n-4$, $\delta_i \ne \delta_j$ при $i \ne j$; (этот пункт включить в пункт д)?);

$(n \ge 3)$ :

(1.н) $\mathbf{G} = \mathbf{V} \sqcup S_a^{n-2}(X) \mapsto \mathbf{G}' = \{X\} \cup \Delta^a \cup \mathbf{V}$, где $\mathbf{V}$ такое, что $\mathbf{V} \setminus \{X\}$ состоит *ровно из одного* элемента вида $\left\{a,\delta_1,...,\delta_{k+1}\right\}$, $\delta_i \in X \setminus \{a\}$, $1 \le i \le k+1$, $k = n-3$, $\delta_i \ne \delta_j$ при $i \ne j$; (этот пункт включить в пункт а)?);

(1.о) продолжаем эту процедуру, действуя аналогично пунктам (1.к)–(1.н).

Возможно, вместо (з)—(м), исключая (к), подойдут пункты

(з*)—(м*) $\mathbf{G} = \mathbf{V} \cup S_a^{n-2}(X) \mapsto \mathbf{G}' = \mathbf{c}\left(\mathbf{V} \setminus \left\{\{a,b\}\right\}\right) \cup \Delta\,_b^a$, где $\mathbf{V}$ – произвольная выпуклость из $\mathfrak{G}_{\neg 0}^{(n-2)}(X)$ такая, что $\{a,b\} \in \mathbf{V}$, $\{a\} \notin \mathbf{V}$, и она уже может содержать элементы вида $\left\{a,b,\delta_1,...,\delta_{k+1}\right\}$, $\delta_i \in X \setminus \{a,b\}$, $1 \le i \le k+1$, $k = n-4$, $\delta_i \ne \delta_j$ при $i \ne j$;

($\rho = 2$):

$(n \ge 4)$ :

(2.а) $\mathbf{G} = S_a^{n-2}(X) \cup S_b^{n-2}(X) \mapsto \mathbf{G}' = \{X\} \cup \Delta^{ab}$;

(2.б) $\mathbf{G} = \mathbf{V} \sqcup \left(S_a^{n-2}(X) \cup S_b^{n-2}(X)\right) \mapsto \mathbf{G}' = \mathbf{V}$, где $\mathbf{V}$ – произвольная выпуклость из $\mathfrak{G}_{\neg 0}^{(n-2)}(X)$ такая, что $C(\mathbf{V}) = \{a,b\}$, т.е. $\{a,b\} \in \mathbf{V}$;

$(n \geq 5)$ :

(2.в) $\mathbf{G} = \mathbf{V} \sqcup S\left({}_a^{n-2}(X) \cup S_b^{n-2}(X)\right) \mapsto \mathbf{G}' = \mathbf{V} \cup \Delta_c^{ab}$ где $\mathbf{V}$ – произвольная выпуклость из $\mathfrak{G}_{\neg 0}^{(n-2)}(X)$ такая, что $C(\mathbf{V}) = \{a,b,c\}$ (т.е. $\{a,b,c\} \in \mathbf{V}$, $\{a,b\} \notin \mathbf{V}$) и она *не содержит два или более* элементов вида $\{a,b,c,\delta_1,...,\delta_k\}$ и *все* элементы вида $\{a,b,c,\delta_1,...,\delta_{k+1}\}$, $\delta_i \in X \setminus \{a,b,c\}$, $1 \leq i \leq k+1$, $k = n-5$, $\delta_i \neq \delta_j$ при $i \neq j$;

(2.г) $\mathbf{G} = \mathbf{V} \sqcup \left(S_a^{n-2}(X) \cup S_b^{n-2}(X)\right) \mapsto \mathbf{G}' = \{X\} \cup \Delta_c^{ab} \cup$

$\cup \left\{\{a,b,c,\delta_1,...,\delta_k\} \notin \mathbf{V} \mid \delta_i \in X \setminus \{a,b,c\}, 1 \leq i \leq k, k = n-5; \delta_i \neq \delta_j, i \neq j\right\}$, где $\mathbf{V}$ – произвольная выпуклость из $\mathfrak{G}_{\neg 0}^{(n-2)}(X)$ такая, что $C(\mathbf{V}) = \{a,b,c\}$ (т.е. $\{a,b,c\} \in \mathbf{V}$, $\{a,b\} \notin \mathbf{V}$) и она *не содержит ровно один* элемент вида $\{a,b,c,\delta_1,...,\delta_k\}$ и *все* элементы вида $\{a,b,c,\delta_1,...,\delta_{k+1}\}$, $\delta_i \in X \setminus \{a,b,c\}$, $1 \leq i \leq k+1$, $k = n-5$, $\delta_i \neq \delta_j$ при $i \neq j$ ;

(2.д) $\mathbf{G} = \mathbf{V} \sqcup \left(S_a^{n-2}(X) \cup S_b^{n-2}(X)\right) \mapsto \mathbf{G}' = \{X\} \cup \Delta_c^{ab}$, где $\mathbf{V}$ – произвольная выпуклость из $\mathfrak{G}_{\neg 0}^{(n-2)}(X)$ такая, что $C(\mathbf{V}) = \{a,b,c\}$ (т.е. $\{a,b,c\} \in \mathbf{V}$, $\{a,b\} \notin \mathbf{V}$) и она *содержит все* элементы вида $\{a,b,c,\delta_1,...,\delta_k\}$ и *не содержит все* элементы вида $\{a,b,c,\delta_1,...,\delta_{k+1}\}$, $\delta_i \in X \setminus \{a,b,c\}$, $1 \leq i \leq k+1$, $k = n-5$, $\delta_i \neq \delta_j$ при $i \neq j$;

(2.е) продолжаем эту процедуру, действуя аналогично пунктам (2.в)–(2.д), до таких множеств $\mathbf{V}$ *включительно*, для которых одновременно выполнены условия:

1°. $\exists \{a,b,\delta_1,...,\delta_k\} \in \mathbf{V}$ такой элемент, что $C(\mathbf{V}) = \{a,b,\delta_1,...,\delta_k\}$ и $\delta_i \in X \setminus \{a,b\}$, $1 \leq i \leq k$, $k = n-4$, $\delta_i \neq \delta_j$ при $i \neq j$;

2°. $\forall \{a,b,\delta_1,...,\delta_k\} \notin \mathbf{V}$, для которых $\delta_i \in X \setminus \{a,b\}$, $1 \leq i \leq k$, $k = n-3$, $\delta_i \neq \delta_j$ при $i \neq j$;

$(n \geq 5)$ :

(2.ж) $\mathbf{G} = \mathbf{V} \sqcup \left(S_a^{n-2}(X) \cup S_b^{n-2}(X)\right) \mapsto \mathbf{G}' = \mathbf{V} \cup \Delta_c^{ab}$ где $\mathbf{V}$ – определяется аналогично пунктам (2.в) и (1.к);

(2.з) $\mathbf{G} = \mathbf{V} \sqcup \left(S_a^{n-2}(X) \cup S_b^{n-2}(X)\right) \mapsto \mathbf{G}' = \Delta_c^{ab} \cup$

$\cup\, \mathbf{c}\left\{\{a,b,c,\delta_1,...,\delta_k\} \in \mathbf{V} \mid \exists \{a,b,c,\delta_1,...,\delta_{k+1}\} \in \mathbf{V}, \{a,b,c,\delta_1,...,\delta_k\} \subset \{a,b,c,\delta_1,...,\delta_{k+1}\}, \right.$

$\left. \delta_i \in X \setminus \{a,b,c\}, 1 \leq i \leq k+1, k = n-5; \delta_i \neq \delta_j, i \neq j\right\} \cup$

$\cup\, \mathbf{c}\left\{\left\{a,b,c,\delta_1,...,\delta_{k+1}\right\} \in \mathbf{V} \mid \delta_i \in X \setminus \{a,b,c\}, 1 \leq i \leq k+1, k = n-5; \delta_i \neq \delta_j, i \neq j\right\}$, где $\mathbf{V}$ – определяется аналогично пунктам (2.г) и (1.л);

(2.и) $\mathbf{G} = \mathbf{V} \sqcup \left(S_a^{n-2}(X) \cup S_b^{n-2}(X)\right) \mapsto \mathbf{G}' = \Delta_c^{ab} \cup$

$\cup\, \mathbf{c}\left\{\left\{a,b,c,\delta_1,...,\delta_{k+1}\right\} \in \mathbf{V} \mid \delta_i \in X \setminus \{a,b,c\}, 1 \leq i \leq k+1, k = n-5; \delta_i \neq \delta_j, i \neq j\right\}$, где $\mathbf{V}$ – определяется аналогично пунктам (2.д) и (1.м);

($n \geq 4$) :

(2.к) $\mathbf{G} = \mathbf{V} \sqcup \left(S_a^{n-2}(X) \cup S_b^{n-2}(X)\right) \mapsto \mathbf{G}' = \{X\} \cup \Delta^{ab} \cup \mathbf{V}$, где $\mathbf{V}$ такое, что $\mathbf{V} \setminus \{X\}$ состоит *ровно из одного* элемента вида $\left\{a,b,\delta_1,...,\delta_{k+1}\right\}$, $\delta_i \in X \setminus \{a,b\}$, $1 \leq i \leq k+1$, $k = n-4$, $\delta_i \neq \delta_j$ при $i \neq j$; (этот пункт включить в пункт а)?);

(2.л) продолжаем эту процедуру, действуя аналогично пунктам (2.ж)–(2.к).

($\rho = 3,...,n-2$): Рассуждения проводятся аналогично.

($\rho = n-1$): Ясно, что этот случай полностью совпадает с $\rho = n$, поскольку для любых $a_i \in X$, $1 \leq i \leq n$, $a_i \neq a_j$ при $i \neq j$, имеет место равенство $S_{a_1}^{n-2}(X) \cup ... \cup S_{a_{n-1}}^{n-2}(X) = S_{a_1}^{n-2}(X) \cup ... \cup S_{a_n}^{n-2}(X)$.

($\rho = n$):

(n.а) $\mathbf{G} = S_{a_1}^{n-2}(X) \cup ... \cup S_{a_n}^{n-2}(X) \cup \{X\} \mapsto \mathbf{G}' = \{X\}$;

(n.б) $\mathbf{G} = \mathbf{V} \cup S_{a_1}^{n-2}(X) \cup ... \cup S_{a_n}^{n-2}(X) \mapsto \mathbf{G}' = \mathbf{V}$ где $\mathbf{V}$ – произвольная выпуклость из $\mathfrak{G}_{\neg 0}^{(n-2)}(X)$ такая, что множество $\mathbf{V} \setminus \{X\}$ состоит из *одного* элемента, а именно, из элемента вида $X \setminus \{\delta\}$, $\delta \in X$.

Теперь перейдем к обоснованию взаимной однозначности построенного соответствия $\varphi$. Возьмем произвольную выпуклость $\mathbf{G}' \in \mathfrak{G}_{\neg 0}^{(n-2)}(X)$. Ясно, что число элементов в $C(\mathbf{G}')$ однозначно определяет значение $\rho(\mathbf{G})$ для прообраза $\mathbf{G} \in \varphi^{-1}(\mathbf{G}')$. Правила построения $\mathbf{G}'$ для данного значении $\rho$ таковы, что они полностью исчерпывают все возможные ее варианты в $\mathfrak{G}_{\neg 0}^{(n-2)}(X)$ с промежуточной разбивкой на два класса выпуклостей – содержащих и не содержащих элементы вида $X \setminus \{a\}$. Стало быть, образ соответствия $\varphi$ совпадает с $\mathfrak{G}_{\neg 0}^{(n-2)}(X)$. То, что $\varphi$ однозначно и инъективно, опять же вытекает из построения: все выпуклости, стоящие как в левых, так и в правых частях выражений $\cdot \mapsto \cdot$, задающих $\varphi$, различны. ■

# 3. Примеры реализации соответствия φ при $n = 2, 3, 4, 5$.

В таблицах 3.1—3.4 приводятся примеры реализации построенного в разделе 2 соответствия $\varphi : \mathfrak{G}_{0}^{(n-1)\backslash(n-2)}(X) \to \mathfrak{G}_{\neg 0}^{(n-2)}(X)$ для $|X| = n = 2, 3, 4, 5$, соответственно. Там, где это не вызывает недоразумений, для записи множеств вида $\{a,b, \ldots,c\}$ используется укороченная форма $ab \ldots c$. Для конечного непустого множества $\mathbf{A} \subset 2^X$ через $\tau(\mathbf{A})$ обозначается невозрастающая конечная последовательность мощностей всех содержащихся в нем элементов. При $\mathbf{A} = \varnothing$ полагаем $\tau(\mathbf{A}) = \varnothing$. В таблицах значения этой последовательности разделяются пробелами. В предпоследнем столбце каждой из таблиц приводится ссылка на пункт правила (ρ. –), по которому реализуется φ в данной строке; в последнем столбце таблиц 3.1, 3.2, 3.3 указывается количество различных выпуклостей $\mathfrak{G}_{0}^{(n-1)\backslash(n-2)}(X)$ (а значит, и $\mathfrak{G}_{\neg 0}^{(n-2)}(X)$), получающихся варьированием **V** и **P** при неизменном $\tau(\mathbf{V} \setminus \{X\})$. (В таблице 3.4 данные для последнего столбца пока не получены.) В последней строке таблиц 3.1, 3.2, 3.3 указывается значение $d_{\neg 0}^{(n-2)}(n)$, совпадающее с суммой чисел, стоящих на всех предыдущих строках.

**Table 3.1.** $n = 2, X = ab$, $S_a^0(X) = \{\varnothing\}, \Delta^a = \varnothing$

| № | $\mathfrak{G}_{0}^{(1)\backslash(0)}(X)$ | | | $\mathfrak{G}_{\neg 0}^{(0)}(X)$ | (ρ. –) | Кол-во |
|---|---|---|---|---|---|---|
| | $\tau(\mathbf{V} \setminus \{X\})$ | **V** | **P** | | | |
| 1. | $\varnothing$ | $ab$ | $S_a^0(X)$ | $\Delta^a; ab$ [*] | ($n$.а)=(2.а) | 1 |
| 2. | 1 | $ab, a$ | $S_a^0(X)$ | $\Delta^a; ab, a$ | ($n$–1.б)=(1.б) | 2 |
| Итог $d_{0}^{(1)\backslash(0)}(2) = d_{\neg 0}^{(0)}(2) =$ | | | | | | 3=3 |
| | | | | | | |

[*] Здесь и ниже в этом столбце считается, что множество $\Delta^a$ включается в $\mathfrak{G}_{\neg 0}^{(0)}(X)$ как подмножество, а не как элемент.

**Table 3.2.** $n = 3, X = abc$, $S_a^1(X) = \{\{b\},\{c\},\varnothing\}, \Delta^a = \{\{a\}\}, \Delta\,_b^a = \varnothing, \Delta^{ab} = \varnothing$

| № | $\mathfrak{G}\,_0^{(2)\backslash(1)}(X)$ | | | $\mathfrak{G}\,_{\neg 0}^{(1)}(X)$ | (ρ. –) | Кол-во |
|---|---|---|---|---|---|---|
| | $\tau(\mathbf{V} \setminus \{X\})$ | $\mathbf{V} \setminus \{X\}$ | **P** | | | |
| 1. | $\varnothing$ | $\varnothing$[†] | $S_a^1(X)$ | $\Delta^a$ [‡] [ = *a*] | (1.а) | 3 |
| 2. | 2 2 1 | *ab, ac, a* | $S_a^1(X)$ | *ab, ac, a* | (1.б) | 3 |
| 3. | 2 | *ab* | $S_a^1(X)$ | $\Delta^a$ ; *ab* [ = *ab, a*] | (1.н) | 6 |
| 4. | $\varnothing$ | $\varnothing$ | $S_a^1(X) \cup S_b^1(X)$ | *abc* [= $\Delta^{ab}$ , *abc*] | (*n*.а) | 1 |
| 5. | 2 | *ab* | $S_a^1(X) \cup S_b^1(X)$ | *ab* [= $\Delta^{ab}$ , *ab*] | (*n*–1.б)=<br>(2.к) | 3 |
| Итог $d\,_0^{(2)\backslash(1)}(3) = d\,_{\neg 0}^{(1)}(3) =$ | | | | | | 16=16 |
| | | | | | | |

**Table 3.3.** $n = 4, X = abcd$, $S_a^2(X) = \{bc, bd, cd, b, c, d, \varnothing\}, \Delta^a = \{a, ab, ac, ad\}, \Delta\,_b^a = \{a, ac, ad\}, \Delta\,_{bc}^a = \varnothing, \Delta^{ab} = \{ab\}, \Delta^{abc} = \varnothing$

| № | $\mathfrak{G}\,_0^{(3)\backslash(2)}(X)$ | | | $\mathfrak{G}\,_{\neg 0}^{(2)}(X)$ | ρ, (-) | Кол-во |
|---|---|---|---|---|---|---|
| | $\tau(\mathbf{V} \setminus \{X\})$ | $\mathbf{V} \setminus \{X\}$ | **P** | | | |
| 1. | $\varnothing$ | $\varnothing$[§] | $S_a^2(X)$ | $\Delta^a$ [**] | (1.а) | 4 |

[†] Здесь и ниже в этом столбце считается, что $X \in \mathbf{V}$.

[‡] Здесь и ниже в этом столбце: (1) носитель *X* не пишется за исключением строки 4, (2) множество $\Delta^{\bullet}$ включается в $\mathfrak{G}\,_{\neg 0}^{(1)}(X)$ как подмножество, а не как элемент.

[§] Здесь и ниже в этом столбце считается, что $X \in \mathbf{V}$.

[**] Здесь и ниже в этом столбце: (1) носитель *X* не пишется за исключением строки 18, (2) множество $\Delta_{\bullet}^{\bullet}$ включается в $\mathfrak{G}\,_{\neg 0}^{(2)}(X)$ как подмножество, а не как элемент.

| | | | | | | |
|---|---|---|---|---|---|---|
| 2. | 1 | $a$ | $S_a^2(X)$ | $a$ | (1.б) | 4 |
| 3. | 2 1 | $ab, a$ | $S_a^2(X)$ | $ab, a$ | (1.б) | 12 |
| 4. | 3 1 | $abc, a$ | $S_a^2(X)$ | $abc, a$ | (1.б) | 12 |
| 5. | 3 2 1 | $abc, ab, a$ | $S_a^2(X)$ | $abc, ab, a$ | (1.б) | 24 |
| 6. | 3 2 1 | $abc, ad, a$ | $S_a^2(X)$ | $abc, ad, a$ | (1.б) | 12 |
| 7. | 3 2 2 1 | $abc, ab, ac, a$ | $S_a^2(X)$ | $abc, ab, ac, a$ | (1.б) | 12 |
| 8. | 3 3 2 1 | $abc, abd, ab, a$ | $S_a^2(X)$ | $abc, abd, ab, a$ | (1.б) | 12 |
| 9. | 3 3 2 2 1 | $abc, abd, ab, ac, a$ | $S_a^2(X)$ | $abc, abd, ab, ac, a$ | (1.б) | 24 |
| 10. | 3 3 3 2 2 2 1 | $abc, abd, acd, ab, ac, ad, a$ | $S_a^2(X)$ | $abc, abd, acd, ab, ac, ad, a$ | (1.б) | 4 |
| 11. | 2 | $ab$ | $S_a^2(X)$ | $\Delta_b^a$ | (1.д) | 12 |
| 12. | 3 2 | $abc, ab$ | $S_a^2(X)$ | $\Delta_b^a, abc$ | (1.м) | 24 |
| 13. | 3 3 2 | $abc, abd, ab$ | $S_a^2(X)$ | $\Delta_b^a, abc, abd, ab$ | (1.м) | 12 |
| 14. | 3 | $abc$ | $S_a^2(X)$ | $\Delta^a, abc$ | (1.н) | 12 |
| 15. | $\varnothing$ | $\varnothing$ | $S_a^2(X) \cup S_b^2(X)$ | $\Delta^{ab}$ | (2.а) | 6 |
| 16. | 3 3 2 | $abc, abd, ab$ | $S_a^2(X) \cup S_b^2(X)$ | $abc, abd, ab$ | (2.б) | 6 |
| 17. | 3 | $abc$ | $S_a^2(X) \cup S_b^2(X)$ | $\Delta^{ab}, abc$ | (2.к) | 12 |
| 18. | $\varnothing$ | $\varnothing$ | $S_a^2(X) \cup S_b^2(X) \cup S_c^2(X)$ | $abcd\ [= \Delta^{abc}, abcd]$ | ($n$,а) | 1 |
| 19. | 3 | $abc$ | $S_a^2(X) \cup S_b^2(X) \cup S_c^2(X)$ | $abc\ [= \Delta^{abc}, abc]$ | ($n$-1.б)=<br>(3.-)<br>как (1.н),<br>(2.к) | 4 |
| Итог $d_0^{(3)\backslash(2)}(4) = d_{\neg 0}^{(2)}(4) =$ | | | | | | 209=209 |
| | | | | | | |

**Table 3.4.** $n = 5, X = abcde$, $S_a^3(X) = \{bcd, bce, bde, cde, bc, bd, be, cd, ce, de, b, c, d, e, \varnothing\}, \Delta^a = \{a, ab, ac, ad, ae, abc, abd, abe, acd, ace, ade\},$
$\Delta_b^a = \{a, ac, ad, ae, acd, ace, ade\}, \Delta_{bc}^a = \{a, ab, ac, ad, ae, abd, abe, acd, ace, ade\}, \Delta_{bcd}^a = \varnothing, \Delta^{ab} = \{ab, abc, abd, abe\}, \Delta_c^{ab} = \{ab, abd, abe\},$
$\Delta_{cd}^{ab} = \varnothing, \Delta^{abc} = \{abc\}, \Delta^{abcd} = \varnothing$

| № | $\mathfrak{G}_0^{(4)\backslash(3)}(X)$ | | | $\mathfrak{G}_{\neg 0}^{(3)}(X)$ | ρ, (-) | Кол-во |
|---|---|---|---|---|---|---|
| | $\tau(\mathbf{V} \setminus \{X\})$ | $\mathbf{V} \setminus \{X\}$ | **P** | | | |
| 1. | $\varnothing$ | $\varnothing$[††] | $S_a^3(X)$ | $\Delta^a$ [‡‡] | (1.а) | 5 |
| 2.*k*<br>$0 \le k \le 4$ | $\underset{k}{2...2}\ 1$ | $a\delta_0, a\delta_1, ..., a\delta_k \mid$<br>$\delta_0 = a, \delta_1 = b, \delta_2 = c, \delta_3 = d, \delta_4 = e$ | $S_a^3(X)$ | **V** | (1.б) | |
| 3.*k*<br>$0 \le k \le 4$ | $3\ \underset{k}{2...2}\ 1$ | $abc, a\delta_0, a\delta_1, ..., a\delta_k \mid$<br>$\delta_0 = a, \delta_1 = b, \delta_2 = c, \delta_3 = d, \delta_4 = e$ | $S_a^3(X)$ | **V** | (1.б) | |
| 4.k<br>$0 \le k \le 4$ | $3\ 3\ \underset{k}{2...2}\ 1$ | $abc, ade, a\delta_0, a\delta_1, ..., a\delta_k \mid$<br>$\delta_0 = a, \delta_1 = b, \delta_2 = c, \delta_3 = d, \delta_4 = e$ | $S_a^3(X)$ | **V** | (1.б) | |
| 5.*k*<br>$0 \le k \le 3$ | $3\ 3\ 2\ \underset{k}{2...2}\ 1$ | $abc, abd, ab, a\delta_0, a\delta_1, ..., a\delta_k \mid$<br>$\delta_0 = a, \delta_1 = c, \delta_2 = d, \delta_3 = e$ | $S_a^3(X)$ | **V** | (1.б) | |
| 6.*k*<br>$0 \le k \le 3$ | $3\ 3\ 3\ 2\ \underset{k}{2...2}\ 1$ | $abc, abd, abe, ab, a\delta_0, a\delta_1, ..., a\delta_k \mid$<br>$\delta_0 = a, \delta_1 = c, \delta_2 = d, \delta_3 = e$ | $S_a^3(X)$ | **V** | (1.б) | |
| 7.*k*<br>$0 \le k \le 2$ | $3\ 3\ 3\ 2\ 2\ \underset{k}{2...2}\ 1$ | $abc, abd, ace, ab, ac, a\delta_0, a\delta_1, ..., a\delta_k \mid$<br>$\delta_0 = a, \delta_1 = d, \delta_2 = e$ | $S_a^3(X)$ | **V** | (1.б) | |

[††] Здесь и ниже в этом столбце считается, что $X \in \mathbf{V}$.

[‡‡] Здесь и ниже в этом столбце: (1) носитель *X* не пишется за исключением строки 63, (2) множество $\Delta_{\bullet}^{\bullet}$ включается в $\mathfrak{G}_{\neg 0}^{(3)}(X)$ как подмножество, а не как элемент.

| | | | | | | |
|---|---|---|---|---|---|---|
| 8.$k$<br>$0 \le k \le 4$ | $4\ \ \underset{k}{2...2}\ \ 1$ | $abcd, a\delta_0, a\delta_1, ..., a\delta_k \mid$<br>$\delta_0 = a, \delta_1 = b, \delta_2 = c, \delta_3 = d, \delta_4 = e$ | $S_a^3(X)$ | **V** | (1.б) | |
| 9.$k$<br>$0 \le k \le 4$ | $4\ \ 3\ \ \underset{k}{2...2}\ \ 1$ | $abcd, abc, a\delta_0, a\delta_1, ..., a\delta_k \mid$<br>$\delta_0 = a, \delta_1 = b, \delta_2 = c, \delta_3 = d, \delta_4 = e$ | $S_a^3(X)$ | **V** | (1.б) | |
| 10. $k$<br>$0 \le k \le 3$ | $4\ \ 3\ \ 2\ \ \underset{k}{2...2}\ \ 1$ | $abcd, abe, ab, a\delta_0, a\delta_1, ..., a\delta_k \mid$<br>$\delta_0 = a, \delta_1 = c, \delta_2 = d, \delta_3 = e$ | $S_a^3(X)$ | **V** | (1.б) | |
| 11. $k$<br>$0 \le k \le 3$ | $4\ \ 3\ \ 3\ \ 2\ \ \underset{k}{2...2}\ \ 1$ | $abcd, abc, abd, ab, a\delta_0, a\delta_1, ..., a\delta_k \mid$<br>$\delta_0 = a, \delta_1 = c, \delta_2 = d, \delta_3 = e$ | $S_a^3(X)$ | **V** | (1.б) | |
| 12. $k$<br>$0 \le k \le 3$ | $4\ \ 3\ \ 3\ \ 2\ \ \underset{k}{2...2}\ \ 1$ | $abcd, abc, abe, ab, a\delta_0, a\delta_1, ..., a\delta_k \mid$<br>$\delta_0 = a, \delta_1 = c, \delta_2 = d, \delta_3 = e$ | $S_a^3(X)$ | **V** | (1.б) | |
| 13. $k$<br>$0 \le k \le 2$ | $4\ \ 3\ \ 3\ \ 2\ \ 2\ \ \underset{k}{2...2}\ \ 1$ | $abcd, abc, ade, ab, ad, a\delta_0, a\delta_1, ..., a\delta_k \mid$<br>$\delta_0 = a, \delta_1 = c, \delta_2 = e$ | $S_a^3(X)$ | **V** | (1.б) | |
| 14. $k$<br>$0 \le k \le 1$ | $4\ \ 3\ \ 3\ \ 2\ \ 2\ \ 2\ \ \underset{k}{2...2}\ \ 1$ | $abcd, abe, ace, ab, ac, ae, a\delta_0, a\delta_1 \mid$<br>$\delta_0 = a, \delta_1 = d$ | $S_a^3(X)$ | **V** | (1.б) | |
| 15. $k$<br>$0 \le k \le 3$ | $4\ \ 3\ \ 3\ \ 3\ \ 2\ \ \underset{k}{2...2}\ \ 1$ | $abcd, abc, abd, abe, ab, a\delta_0, a\delta_1, ..., a\delta_k \mid$<br>$\delta_0 = a, \delta_1 = c, \delta_2 = d, \delta_3 = e$ | $S_a^3(X)$ | **V** | (1.б) | |
| 16. $k$<br>$0 \le k \le 2$ | $4\ \ 3\ \ 3\ \ 3\ \ 2\ \ 2\ \ \underset{k}{2...2}\ \ 1$ | $abcd, abc, abd, ace, ab, ac, a\delta_0, a\delta_1, ..., a\delta_k \mid$<br>$\delta_0 = a, \delta_1 = d, \delta_2 = e$ | $S_a^3(X)$ | **V** | (1.б) | |
| 17. $k$<br>$0 \le k \le 1$ | $4\ \ 3\ \ 3\ \ 3\ \ 2\ \ 2\ \ 2\ \ \underset{k}{2...2}\ \ 1$ | $abcd, abe, ace, acd, ab, ac, ae, a\delta_0, a\delta_1, ..., a\delta_k \mid$<br>$\delta_0 = a, \delta_1 = d$ | $S_a^3(X)$ | **V** | (1.б) | |
| 18. | $4\ \ 3\ \ 3\ \ 3\ \ 2\ \ 2\ \ 2\ \ 2\ \ 1$ | $abcd, abe, ace, ade, ab, ac, ad, ae, a$ | $S_a^3(X)$ | **V** | (1.б) | |
| 19. $k$<br>$0 \le k \le 4$ | $4\ \ 4\ \ 3\ \ \underset{k}{2...2}\ \ 1$ | $abcd, abce, abc, a\delta_0, a\delta_1, ..., a\delta_k \mid$<br>$\delta_0 = a, \delta_1 = b, \delta_2 = c, \delta_3 = d, \delta_4 = e$ | $S_a^3(X)$ | **V** | (1.б) | |
| 20. $k$<br>$0 \le k \le 3$ | $4\ \ 4\ \ 3\ \ 3\ \ 2\ \ \underset{k}{2...2}\ \ 1$ | $abcd, abce, abc, abd, ab, a\delta_0, a\delta_1, ..., a\delta_k \mid$<br>$\delta_0 = a, \delta_1 = c, \delta_2 = d, \delta_3 = e$ | $S_a^3(X)$ | **V** | (1.б) | |
| 21. $k$<br>$0 \le k \le 2$ | $4\ 4\ 3\ 3\ \hookleftarrow$<br>$2\ 2\ \underset{k}{2 \ldots 2}\ 1$ | $abcd, abce, abc, ade, ad, ae, a\delta_0, a\delta_1, \ldots, a\delta_k \mid$<br>$\delta_0 = a, \delta_1 = b, \delta_2 = c$ | $S_a^3(X)$ | **V** | (1.б) | |
| 22. $k$<br>$0 \le k \le 3$ | $4\ 4\ 3\ 3\ 3\ \hookleftarrow$<br>$2\ \underset{k}{2 \ldots 2}\ 1$ | $abcd, abce, abc, abd, abe, ab, a\delta_0, a\delta_1, \ldots, a\delta_k \mid$<br>$\delta_0 = a, \delta_1 = c, \delta_2 = d, \delta_3 = e$ | $S_a^3(X)$ | **V** | (1.б) | |
| 23. $k$<br>$0 \le k \le 2$ | $4\ 4\ 3\ 3\ 3\ \hookleftarrow$<br>$2\ 2\ \underset{k}{2 \ldots 2}\ 1$ | $abcd, abce, abc, abd, ace, ab, ac, a\delta_0, a\delta_1, \ldots, a\delta_k \mid$<br>$\delta_0 = a, \delta_1 = d, \delta_2 = e$ | $S_a^3(X)$ | **V** | (1.б) | |
| 24. $k$<br>$0 \le k \le 1$ | $4\ 4\ 3\ 3\ 3\ \hookleftarrow$<br>$2\ 2\ 2\ \underset{k}{2 \ldots 2}\ 1$ | $abcd, abce, abc, abd, ade, ab, ad, ae, a\delta_0, a\delta_1, \ldots, a\delta_k \mid$<br>$\delta_0 = a, \delta_1 = c$ | $S_a^3(X)$ | **V** | (1.б) | |
| 25. | | | | | | |
| 26. | 2 | $ab$ | $S_a^3(X)$ | $\Delta_b^a, ab$ | (1.в) | |
| 27. | 3 2 | $abc, ab$ | $S_a^3(X)$ | $\Delta_b^a, abc, ab$ | (1.в) | |
| 28. | 3 3 2 | $abc, abd, ab$ | $S_a^3(X)$ | $\Delta_b^a, abe$ | (1.г) | |
| 29. | 3 3 3 2 | $abc, abd, abe, ab$ | $S_a^3(X)$ | $\Delta_b^a$ | (1.д) | |
| 30. | 4 2 | $abcd, ab$ | $S_a^3(X)$ | $\Delta_b^a, abcd, ab$ | (1.к) | |
| 31. | 4 3 2 | $abcd, abc, ab$ | $S_a^3(X)$ | $\Delta_b^a, abcd, abc, ab$ | (1.к) | |
| 32. | 4 3 2 | $abde, abc, ab$ | $S_a^3(X)$ | $\Delta_b^a, abde, abc, ab$ | (1.к) | |
| 33. | 4 3 3 2 | $abcd, abc, abd, ab$ | $S_a^3(X)$ | $\Delta_b^a, abcd, abc, abd, ab\ [= \Delta_{be}^a, abcd]$ | (1.л) = | |
| 34. | 4 3 3 2 | $abce, abc, abd, ab$ | $S_a^3(X)$ | $\Delta_b^a, abce, abc\ [= \Delta_{be}^a, abce \setminus abd\ ]$ | (1.л) = | |
| 35. | 4 3 3 3 2 | $abcd, abc, abd, abe, ab$ | $S_a^3(X)$ | $\Delta_b^a, abcd$ | (1.м) | |
| 36. | 4 4 3 2 | *abcd*, *abce*, *abc*, *ab* | $S_a^3(X)$ | $\Delta_b^a$, *abcd*, *abce*, *abc*, *ab* | (1.к) | |
| 37. | 4 4 3 3 2 | *abcd*, *abce*, *abc*, *abd*, *ab* | $S_a^3(X)$ | $\Delta_b^a$, *abcd*, *abce*, *abc*, *abd*, *ab* [= $\Delta_{be}^a$, *abcd*, *abce*] | (1.л) | |
| 38. | 4 4 3 3 3 2 | *abcd*, *abce*, *abc*, *abd*, *abe*, *ab* | $S_a^3(X)$ | $\Delta_b^a$, *abcd*, *abce*, *abc* | (1.м) | |
| 39. | 4 4 4 3 3 3 2 | *abcd*, *abce*, *abde*, *abc*, *abd*, *abe*, *ab* | $S_a^3(X)$ | $\Delta_b^a$, *abcd*, *abce*, *abde*, *abc*, *abd*, *abe*, *ab* [= $\Delta_{be}^a$, *abcd*, *abce*, *abde*, *abe*] | (1.м) | |
| 40. | | | | | | |
| 41. | 3 | *abc* | $S_a^3(X)$ | $\Delta_{bc}^a$ | (1.з) | |
| 42. | 4 3 | *abcd*, *abc* | $S_a^3(X)$ | $\Delta_{bc}^a$, *abcd*<br>*Нет abde* | (1.о) как (1.з), (1.м) | |
| 43. | 4 4 3 | *abcd*, *abce*, *abc* | $S_a^3(X)$ | $\Delta_{bc}^a$, *abcd*, *abce*, *abc* | (1.о) как (1.з), (1.м) | |
| 44. | | | | | | |
| 45. | 4 | *abcd* | $S_a^3(X)$ | $\Delta^a$, *abcd* | (1.н) | |
| 46. | | | | | | |
| 47. | $\varnothing$ | $\varnothing$ | $S_a^3(X) \cup S_b^3(X)$ | $\Delta^{ab}$ | (2.а) | |
| 48. | 2 | *ab* | $S_a^3(X) \cup S_b^3(X)$ | *ab* = **V** | (2.б) | |
| 49. | 3 2 | *abc*, *ab* | $S_a^3(X) \cup S_b^3(X)$ | *abc*, *ab* = **V** | (2.б) | |
| 50. | 4 3 2 | *abcd, abc, ab* | $S_a^3(X) \cup S_b^3(X)$ | *abcd, abc, ab* **= V** | (2.б) | |
| 51. | 4 4 3 2 | *abcd, abce, abc, ab* | $S_a^3(X) \cup S_b^3(X)$ | *abcd, abce, abc, ab***= V** | (2.б) | |
| 52. | | | | | | |
| 53. | 3 | *abc* | $S_a^3(X) \cup S_b^3(X)$ | $\Delta_c^{ab}$ | (2.д) | |
| 54. | 4 3 | *abcd, abc* | $S_a^3(X) \cup S_b^3(X)$ | $\Delta_c^{ab}$, *abcd* | (2.и) | |
| 55. | 4 4 3 | *abcd, abce, abc* | $S_a^3(X) \cup S_b^3(X)$ | $\Delta_c^{ab}$, *abcd, abce, abc* | (2.и) | |
| 56. | | | | | | |
| 57. | 4 | *abcd* | $S_a^3(X) \cup S_b^3(X)$ | $\Delta^{ab}$, *abcd* | (2.к) | |
| 58. | | | | | | |
| 59. | $\varnothing$ | $\varnothing$ | $S_a^3(X) \cup S_b^3(X) \cup$<br>$\cup S_c^3(X)$ | *abc* = $\Delta^{abc}$ | (3.-)<br>как (1.а), (2.а) | |
| 60. | 4 | *abcd* | $S_a^3(X) \cup S_b^3(X) \cup$<br>$\cup S_c^3(X)$ | $\Delta^{abc}$, *abcd* | (3.-)<br>как (1.н), (2.к) | |
| 61. | 4 4 3 | *abcd, abce, abc* | $S_a^3(X) \cup S_b^3(X) \cup$<br>$\cup S_c^3(X)$ | *abcd, abce, abc* | (3.-)<br>как (1.б), (2.б) | |
| 62. | | | | | | |
| 63. | $\varnothing$ | $\varnothing$ | $S_a^3(X) \cup S_b^3(X) \cup$<br>$\cup S_c^3(X) \cup S_d^3(X)$ | *abcde* [=$\Delta^{abcd}$, *abcde*] | (*n*,а) | |
| 64. | 4 | *abcd* | $S_a^3(X) \cup S_b^3(X) \cup$<br>$\cup S_c^3(X) \cup S_d^3(X)$ | *abcd* [=$\Delta^{abcd}$, *abcd*] | (*n*-1.б)=<br>(3.-) | 5 |
| | | | | | как (1.н), (2.к) | |
| Итог $d_{0}^{(4)\backslash(3)}(5) = d_{\neg 0}^{(3)}(5) =$ | | | | | | (=11 851) |
| | | | | | | |

# СПИСОК ЦИТИРОВАННОЙ ЛИТЕРАТУРЫ